\documentclass{amsart}
\usepackage{graphicx}
\usepackage{amssymb}
\usepackage[new]{old-arrows}
\usepackage{comment}

\usepackage{thmtools} 
\usepackage{thm-restate}
\usepackage{cancel}
\usepackage{enumitem}
\usepackage[pagebackref,colorlinks,citecolor=blue,linkcolor=red]{hyperref}
\usepackage{cleveref}
\renewcommand*{\backrefalt}[4]{\ifcase #1 (Not cited).\or (Cited p.~#2).\else (Cited pp.~#2).\fi} 

\usepackage{tikz}
\usetikzlibrary{decorations.pathmorphing}

\renewcommand*{\backrefalt}[4]{\ifcase #1 (Not cited).\or (Cited p.~#2).\else (Cited pp.~#2).\fi} 

\usepackage{multicol}
\tikzset{snake it/.style={decorate, decoration=snake}}
\usetikzlibrary{automata}
\usetikzlibrary{cd}

\usepackage{cite}
\usepackage{color}
\usepackage[pagebackref,colorlinks,citecolor=blue,linkcolor=red]{hyperref}

\usepackage[T1]{fontenc}
\usepackage[utf8]{inputenc}

\newtheorem{thm}{Theorem}[section]

\newtheorem{question}[thm]{Question}

\newtheorem{example}[thm]{Example}

\newtheorem{cor}[thm]{Corollary}
\newtheorem{remark}[thm]{Remark}
\newtheorem{lemma}[thm]{Lemma}

\newtheorem{prop}[thm]{Proposition}
\newtheorem{definition}[thm]{Definition}
\newtheorem{clm}[thm]{Claim}

\crefname{inequality}{inequality}{inequalities}
\Crefname{inequality}{Inequality}{Inequalities}

\newcommand{\R}{\mathbb{R}}
\newcommand{\Z}{\mathbb{Z}}
\newcommand{\N}{\mathbb{N}}

\newcommand{\diam}{\mathrm{diam}}
\newcommand{\hull}{\mathrm{hull}}

\newcommand{\id}{\mathrm{id}}

 \newcommand{\op}{\overline{p}}
 \newcommand{\oq}{\overline{q}}
  \newcommand{\oa}{\overline{a}}
   \newcommand{\ob}{\overline{b}}
    \newcommand{\oc}{\overline{c}}

 \newcommand{\calA}{\mathcal A}
  \newcommand{\calB}{\mathcal B}
 \newcommand{\calX}{\mathcal X}
 
 \newcommand{\calH}{\mathcal H}

 \newcommand{\calM}{\mathcal M}
  
  \newcommand{\calD}{\mathcal D}
  \newcommand{\calY}{\mathcal Y}
   \newcommand{\calZ}{\mathcal Z}
   \newcommand{\calP}{\mathcal P}
        \newcommand{\calN}{\mathcal N}
 \newcommand{\calQ}{\mathcal Q}
 
 \newcommand{\mm}{\mathfrak{m}}
 
 \newcommand{\Cay}{\mathrm{Cay}}

\newcommand{\XO}{\mathcal{X}^{\omega}}

\newcommand{\go}{\mathfrak{0}}

\newcommand{\hB}{\widehat{B}}
\newcommand{\hX}{\widehat{\calX}}
\newcommand{\hx}{\hat{x}}

\newcommand{\ha}{\hat{a}}
\newcommand{\hb}{\hat{b}}

\newcommand{\hd}{\hat{d}}

\newcommand{\hgo}{\hat{\go}}

\newcommand{\Isom}{\mathrm{Isom}}

\newcommand{\BX}{\calB\calX}

\newcommand{\MCG}{\mathcal{MCG}}

\usepackage{todonotes}

\newtheorem{thmi}{Theorem}
\newtheorem{cori}[thmi]{Corollary}

\begin{document}

\title[NPC properties of LQC groups]{Non-positive curvature properties of quasi-cubical metrics via web graphs}


 \author[Durham]{Matthew Gentry Durham}
 \address{Department of Mathematics and Statistics, CUNY Hunter College and the Graduate Center, New York, NY}
 \email{matthew.durham@hunter.cuny.edu}

 \author[Eastham]{Becky Eastham}
 \address{Department of Mathematics, University of California, Riverside, CA }
 \email{becky.eastham@ucr.edu}

\begin{abstract}
    We establish a number of desirable non-positive curvature properties for the quasi-cubical metrics on mapping class groups (and colorable hierarchically hyperbolic groups, more generally) recently developed by Durham--Minsky--Sisto.  These quasi-cubical metrics are a family of $\ell^p$-type metrics for $1 \leq p \leq \infty$ imported from CAT(0) cube complexes via rough isometries.

    When $p \in \{1,2,\infty\}$, we prove that stable subsets are strongly contracting and deduce genericity of hyperbolic elements (e.g., pseudo-Anosovs), growth tightness, and growth rate gaps for these metrics, establishing analogues of results of Sisto--Zalloum and Ding--Mart\'inez-Granado--Zalloum in this setting.  We also show that the $\ell^{\infty}$-type metrics are coarsely injective, recovering a result of Haettel--Hoda--Petyt.

    These growth-related applications require actions on geodesic spaces, while these quasi-cubical metrics are only rough geodesic.  Our main technical result shows that any roughly geodesic space is equivariantly roughly isometric to a graph.
    
\end{abstract}

\maketitle

\section{Introduction}

The mapping class group $\MCG(S)$ of a finite type surface $S$ long evaded the tidy framework of acting geometrically on a space with large-scale nonpositive curvature.  Instead, many of the major breakthroughs about its coarse geometry \cite{behrstock2008dimension, BKMM:qirigid, BBF, HHS_quasi, HHP, DMS_FJ} involved its actions on the hierarchical family of Gromov hyperbolic curve graphs, as first developed by Masur--Minsky \cite{MM_I, MM_II} and axiomatized by Behrstock--Hagen--Sisto \cite{HHS_II}.

However, there has been a sea change in recent years, first with Haettel--Hoda--Petyt's construction of coarsely injective metrics on $\MCG(S)$ \cite{HHP} (see also \cite{petyt2024constructing}), while more recently Durham--Minsky--Sisto \cite{DMS_FJ} built  asymptotically CAT(0) metrics.  Both of these constructions are {\em quasi-cubical}, in the sense that they are defined either directly using cube complexes \cite{HHP, DMS_FJ} or cubically-inspired wall space techniques \cite{petyt2024constructing}.  They all have their genesis in the cubical approximation machinery for {\em hierarchically hyperbolic spaces} (HHSes) developed by Behrstock--Hagen--Sisto \cite{HHS_quasi, Bow:cubulation, Dur_infcube}.

In this article, we focus on the infinite family of quasi-cubical metrics introduced in \cite{DMS_FJ}. For each $1 \leq p \leq \infty$, there is a metric $d_p$ which is analogous to the $\ell^p$-metric on a CAT(0) cube complex.  Our main goal is to establish strong non-positive curvature properties for these metrics.  We briefly summarize our results:

\begin{thmi}\label{thmi:main}
    For any colorable hierarchically hyperbolic group $G$, we have:
\begin{enumerate}
    \item For $p \in \{1,2,\infty\}$, stable subgroups of $G$ are strongly contracting in $d_p$.
    \item Hyperbolic elements of $G$ are generic in the sense of growth rates.
    \item $G$ is growth tight and satisfies growth gap properties.
    \item The metric $d_{\infty}$ is coarsely injective.
    \item $G$ acts geometrically on an asymptotically CAT(0) graph.
\end{enumerate}
\end{thmi}

Item (1) was established by Sisto--Zalloum \cite{sisto2024morse} for injective spaces and hence for the coarsely injective metrics developed by \cite{HHP, petyt2024constructing}, while items (2) and (3) were established by Ding--Mart\'inez-Granado--Zalloum \cite{DDZ} for those same metrics utilizing \cite{sisto2024morse}.  Hence, by item (4), we recover versions of their results for our coarsely injective metric $d_{\infty}$ on colorable HHGs.  More importantly, we expand them to the non-coarsely injective metrics $d_1,d_2$; see Subsection \ref{subsec:growth intro}.

On the other hand, item (5) strengthens \cite[Theorem A]{DMS_FJ}, which constructs a geometric action on a roughly geodesic asymptotically CAT(0) space.  Most quasi-cubical metrics are only \emph{roughly geodesic}, i.e., points are connected by $(1,C)$-quasi-geodesics for uniform $C$.  In fact, the results in the literature facilitating items (2) and (3) also require an action on a geodesic metric space\cite{arzhantseva2015growth, yang2020genericity}.  For the coarsely injective metrics constructed in \cite{HHP, petyt2024constructing}, one can pass (up to rough isometry) to the injective hull \cite{Lang:injective}.

In our more general setting, we need a different strategy.  To obtain these applications, we produce graphical models for roughly geodesic spaces in complete generality.  Since it may be of independent interest, we highlight it here; see Subsection \ref{subsec:web graph intro} for a detailed discussion:

\begin{thmi}\label{thmi:web graph main}
    For every $C>0$ there exists $K=K(C)>0$ so that for any $C$-roughly geodesic space $\calX$,  there exists a geodesic weighted graph $\BX$ on which $\Isom(\calX)$ acts by graph automorphisms and an $\Isom(\calX)$-equivariant $K$-rough isometry $\phi_{\calX}:\BX \to \calX$.
\end{thmi}

The requirement that the map $\phi_{\calX}$ is an equivariant rough isometry is key, as it allows us to transfer strong nonpositive curvature properties from $\calX$ to the graphical model $\BX$ that are not invariants under general quasi-isometries, such as having strongly contracting elements, coarse injectivity, and being asymptotically CAT(0) (see Theorem \ref{thmi:transfer}).  Notably, even in the presence of a geometric group action $G \curvearrowright \calX$, the quasi-isometries provided by the Milnor--Schwartz will usually not be rough isometries.

Moreover, we prove that any proper roughly geodesic metric space is roughly isometric to a graph with countable valence, and when there is a geometric action $G \curvearrowright \calX$, that the graph can be forced to have bounds on edge lengths; see Theorems \ref{thmi:web graph, detailed} and \ref{thmi:web graph no group} below.

We note that our graphical model construction converts (infinite) roughly geodesic spaces into locally infinite connected graphs.  We suspect that this may be unavoidable in certain contexts if one requires an equivariant rough isometry. 

\smallskip
To discuss our results in more detail, we first introduce the framework in which we work and the techniques that we develop.

\subsection{Quasi-cubical metrics from cubical approximations}

Perhaps the main impact of the notion of hierarchical hyperbolicity on the study of mapping class groups and Teichm\"uller spaces has been the importation of ideas and techniques from the world of CAT(0) cube complexes.  The cubical model machinery of Behrstock--Hagen--Sisto \cite{HHS_quasi} made a rough analogy concrete by providing a family of CAT(0) cube complexes to which one could export geometric problems via quasi-median quasi-isometries.  These techniques were subsequently generalized to an HHS-like family of coarse median spaces by Bowditch \cite{Bowditch_hulls}, and then refined and extended to also allow for modeling points at infinity in \cite{Dur_infcube}. 

Building on \cite{DMS_bary, Dur_infcube}, the main technical innovation in \cite{DMS_FJ} is a dramatic strengthening of these cubical approximation techniques for colorable HHSes like mapping class groups and Teichm\"uller spaces (see Remark \ref{rem:colorable}).  In particular, \cite[Theorem F]{DMS_FJ} provides a family of CAT(0) cube complexes which model the geometry of finite sets in these spaces like the family of charts in a manifold, where the analogue of ``transition maps'' are rough cubical isomorphisms.  For our purposes, it will be sufficient to work in the setting of coarse median spaces satisfying the properties in that theorem (see Definition \ref{defn:LQC}), allowing us to avoid utilizing hierarchical hyperbolicity directly.

\smallskip
To aid the discussion, we refer to any coarse median space satisfying Definition \ref{defn:LQC} as a \textbf{\em locally quasi-cubical (LQC)} space\footnote{``Local quasi-cubicality'' was used in \cite{DZ22} to refer to coarse median spaces that satisfying the cubical approximation theorem from \cite{HHS_quasi} for median hulls of finite sets of points.  This property was later referred to as ``strongly coarse median'' in \cite{petyt2024constructing}.  We have chosen to re-purpose the LQC terminology for \cite{DZ22} from the stabilized version from \cite{DMS_FJ} because it is more descriptive.}.  Similarly, when a group $G$ acts geometrically on such an LQC space $\calX$, we require that it preserve the LQC structure (Definition \ref{defn:LQC}), in which case we say that $\calX$ admits a \textbf{\em $G$-LQC structure} and that $G$ is an \textbf{\em LQC group}.  We note that CAT(0) cube complexes are trivially all LQC spaces but are not all hierarchically hyperbolic \cite{shepherd2025cubulation}.

 For each $1 \leq p \leq \infty$, one can endow an LQC space $\calX$ with a metric $d_p$, with the identity inducing a uniform quasi-isometry to the original metric on $\calX$ (see \cite[Proposition 3.11]{DMS_FJ} and Subsection \ref{subsec:cubical metrics}).  We refer to these metrics as \textbf{\em quasi-cubical metrics}.  Each $d_p$ metric is induced from the $\ell^p$-metric on the family of cube complexes in the LQC structure, with a $G$-LQC structure inducing an action of $G$ by isometries.  Importantly, the chart maps are rough isometries (see Theorem \ref{thm:dp-properties}), meaning one can export many geometric problems to CAT(0) cube complexes while only paying the cost of an additive error.  This is crucial since many properties are invariants of rough isometries but not general quasi-isometries (Theorem \ref{thmi:transfer}).

\smallskip
Notably, \cite[Theorem A]{DMS_FJ} shows that the $d_2$ metric is \textbf{\em asymptotically CAT(0)} in the sense of Kar \cite{Kar_asymp}, which roughly says that triangles in $(\calX,d_p)$ satisfy the CAT(0) inequality up to a sublinear error in the diameter of the triangle (see Definition \ref{defn:asymp CAT0}).  This property is sufficiently strong to build a visual boundary endowing $(\calX, d_p)$ with a $\calZ$-structure \cite{bestvina1996local, Dra:BM_formula} when $\calX$ has finite Assuad-Nagata dimension \cite[Theorem B]{DMS_FJ}, and to prove the $K$-theoretic Farrell--Jones conjecture \cite{luck2025isomorphism} for many HHGs \cite{DMS_FJ,allcock2026hierarchical}.

\begin{example}
    For a basic example, consider any $\mathbb{Z}^2$-lattice in $\mathbb R^2$ with the induced Euclidean metric.  This metric on $\mathbb Z^2$ is not geodesic, but it is equivariantly roughly geodesic (Lemma \ref{lem:group to almost}) and asymptotically CAT(0) (Theorem \ref{thmi:transfer}).
\end{example}
This article further explores properties of these metrics for a variety of values of $p$ including $p=2$.  We will first focus on nonpositive curvature properties and then discuss applications of these.  We note that we were unable to utilize the asymptotically CAT(0) property to derive any of our main applications, as errors in computations build sublinearly instead of additively.

\subsection{Strong contraction}

Our first results relate to hyperbolic subspaces of LQC spaces.  For $\calX$ a metric space, say a set $Y\subset\calX$ is \textbf{\em stable} \cite{DurhamTaylor:stability} if any pair of points $a,b \in Y$ is connected by a uniformly Morse quasigeodesic contained in $Y$ (see Definition \ref{defn:Morse}).  We note that stability for $Y$ is stronger than requiring $Y$ be Morse \cite{tran2019strongly}, though these properties coincide for quasi-geodesics in general and for sets in HHSes \cite{kim2014geometry, russell2023convexity}.

On the other hand, a subspace $Y \subset \calX$ is \textbf{\em $D$-strongly contracting} for $D>0$ if the closest point projection of every metric ball disjoint from $Y$ has diameter bounded by $D$.   Importantly, stability is a quasi-isometry invariant, while strong contraction is not. Further, the former property implies the latter but not vice-versa \cite[Example 3.2]{arzhantseva2017characterizations}, even for Cayley graphs of mapping class groups \cite{RV18}.

\smallskip
Our first result says that these properties are equivalent in an LQC space:

\begin{thmi}\label{thmi:contracting}
    Let $\calX$ be an LQC space and $p\in\{1, 2, \infty\}$.  Then stable subsets are strongly contracting quantitatively in $d_p$.  In particular, Morse elements of an LQC group are strongly contracting quantitatively in $d_p$.
\end{thmi}

By ``quantitatively'', we mean that contracting constant is determined by the Morse gauge of the quasigeodesic.  The reader should compare with \cite[Theorem A]{sisto2024morse} about Morse subsets of injective spaces.  Pseudo-Anosovs are strongly contracting on Teichm\"uller space with respect to the Teichm\"uller metric by work of Minsky \cite{minsky96quasi}.

In fact, we prove the above result for any $p$ for which the $\ell^p$ metric on a CAT(0) cube complex satisfies the property that Morse quasi-geodesics are strongly contracting (Theorem \ref{thm:contracting, precise}).  Given the non-positive curvature properties of general $\ell^p$ metrics on CAT(0) cube complexes \cite{HHP_pmetrics}, we ask the following question of intrinsic interest:

\begin{question}
    For which $1 \leq p \leq \infty$ are stable or Morse subsets strongly contracting quantitatively with respect to the $\ell^p$ metric on a CAT(0) cube complex?
\end{question}

In Corollary \ref{cor:d_inf_injective} below, we show that the $d_{\infty}$ metric on any LQC space is \textbf{\em coarsely injective} \cite{chalopin2025helly}, recovering \cite[Theorem A]{HHP} and \cite[Theorem E]{petyt2024constructing} for colorable HHGs.  This allows us to say more regarding strong contraction for $d_{\infty}$:

\begin{thmi}
    For any LQC space, the metric $d_{\infty}$ is coarsely injective.  Hence Morse subsets are strongly contracting quantitatively by \cite[Theorem A]{sisto2024morse}.
\end{thmi}

As a consequence of \cite[Theorem F]{sisto2024morse}, we recover the following large-scale non-positive curvature features for LQC spaces and groups, which follow for strong coarse median spaces (Definition \ref{defn:strong coarse median}) from that theorem and \cite[Theorem F]{petyt2024constructing}:

\begin{cori}\label{cori:Morse ltg}
    LQC spaces are Morse local-to-global.  Moreover, a non-elementary LQC group is acylindrically hyperbolic if and only if it contains a Morse element.
\end{cori}

Acylindrical hyperbolicity is a very general notion of nonpositive curvature for groups, developed by Osin \cite{Osin:acyl} out of work of Bowditch \cite{bowditch2008tight} and Sela \cite{sela1997acylindrical}.  The backwards direction, which follows from Theorem \ref{thmi:contracting} and \cite[Theorem G]{sisto2024morse}, is new, as all acylindrically hyperbolic groups contain Morse elements.

A metric space is \emph{Morse local-to-global} if every local Morse quasi-geodesic is globally Morse (Definition \ref{defn:Morse ltg}).  This concept was introduced by Russell--Spriano--Tran \cite{russell2022local} and has useful consequences such as an automatic structure for Morse geodesics and rationality of the growth of stable subgroups \cite{cordes2022regularity}; see also \cite{he2024sigma, abbott2026connections, drutu2025weak} for connections to Morse boundaries.

\smallskip

  In another direction, Yang \cite{yang2022conformal} has developed a theory of Patterson--Sullivan measures for groups acting geometrically on spaces admitting compactifications satisfying certain nonpositive curvature axioms, of which strong contraction is a key ingredient.  On the other hand, the asymptotically CAT(0) metric on $\MCG(S)$ produced by \cite{DMS_FJ} (more generally, for any proper colorable hierarchically hyperbolic group) admits a visual compactification  which would satisfy Yang's axioms if our quasi-cubical metrics were geodesic and not only roughly geodesic.

\begin{question}
    Does Yang's axiomatic framework work for roughly geodesic spaces?
\end{question}

A positive answer would, for instance, allow one to prove logarithmic spiraling for convex cocompact subgroups in the sense of Hersonsky--Paulin \cite{hp2010} via forthcoming work of the first author with Bray and Wu \cite{BDW_spiraling}.

We note that our web graph construction, which we discuss next, does not help us in this case, as it always produces a locally infinite weighted graph, similar to situation with the injective hull of $\MCG(S)$ with respect to a coarsely injective metric, which is likely infinite dimensional. 

\subsection{Web graphs}\label{subsec:web graph intro}

A basic technical complication of working with the quasi-cubical metrics from \cite{DMS_FJ, HHP, petyt2024constructing} is that they are only roughly geodesic metrics, while results in the literature that one might want to cite (e.g., \cite{arzhantseva2015growth, yang2020genericity}) require an action on a geodesic space (see also Remark \ref{rem:growth gap gap}).  For coarsely injective metrics, one can pass to the injective hull \cite{lang2013injective}, a usually infinite dimensional (and hence not proper) geodesic space which is roughly isometric to the original space.  However, this solution does not apply in our more general setting.

To circumvent this, we introduce a general technique for constructing a graphical model $\hX$, which we call a \textbf{\em web graph} (see Subsection \ref{sec:graph models}),  for any roughly geodesic space $\calX$.  Crucially, the web graph $\hX$ models $\calX$ up to rough isometry (unlike a Cayley graph).  This allows us to transfer properties of $\calX$ and group actions on $\calX$ to $\hX$; see Theorem \ref{thmi:transfer} below.

The case where there is a geometric action $G \curvearrowright \calX$ is the nicest, so we describe it first.  In this case, the web graph $\hX$ over $\calX$ is constructed by building a graph over an orbit of $G$ in $\calX$, where one first adds an edge of length $d_{\calX}(a,b)$ between each pair $a,b$ of orbit points and then ``pins'' these edges down using an equivariant family of rough geodesics in the orbit of $G$.  The graph $\hX$ is \emph{weighted} (edge lengths are variable), \emph{uniformly discrete} (edge lengths are uniformly bounded above and below) (Proposition \ref{prop:web graph, body}), locally (countably) infinite, and geodesic (Proposition \ref{prop:web graphs are geodesic}).  In fact, these added edges are the unique geodesics between their endpoints (Lemma \ref{lem:geodesics in hX}), leading to a proof that web graphs are geodesic (Proposition \ref{prop:web graphs are geodesic}) and a complete description of geodesics in $\hX$ (Lemma \ref{lem:description of geodesics}).  We note that the lack of properness mirrors the coarsely injective setting.


\smallskip

We will now describe a few variations of this construction.  We say a weighted graph is \emph{countable} when it has countable valence and  \emph{uniformly discrete} when there are constants $0<E_1<E_2$ with $E_1 < l(e) < E_2$ for each edge $e$.  The following then makes Theorem \ref{thmi:web graph main} more precise, see Theorem \ref{thm:web graph, with equivariance}:

\begin{thmi}\label{thmi:web graph, detailed}
    For every $C>0$ there exists $K = K(C)>0$ so that the following holds.  If $G$ is a finitely generated group acting properly on a $C$-roughly geodesic space $\calX$, then we have:
    \begin{enumerate}
        \item $\hX$ is a connected, countable weighted graph on which $G$ acts by graph automorphisms.
        \item There is a $G$-equivariant $K$-rough isometry $\phi_G:\calX \to \hX$.
        \item If also $G$ acts $D$-coboundedly on $\calX$, then the $G$-action on $\hX$ is geometric and $\hX$ is uniformly discrete with bounds depending only on $C$ and $D$.
    \end{enumerate} 
\end{thmi}

In fact, our construction does not require a group action, and we have the following general result when $\calX$ is proper, see Theorem \ref{thm:web graph, no equivariance}.

\begin{thmi}\label{thmi:web graph no group}
    For any $C>0$ there exists $K = K(C)>0$ so that the following holds.  Let $\calX$ be a proper $C$-roughly geodesic metric space.  Then there exists a connected, countable, uniformly discrete weighted graph $\hX$ and a $K$-rough isometry $\phi:\calX \to \hX$. 
\end{thmi}

Both the equivariant and non-equivariant constructions above appears to be new, even for Euclidean spaces.  Since our graphs are necessarily locally infinite in the cases of interest, it would be interesting to know in which contexts our web graph construction could be replaced by a locally finite rough isometry model, with or without an equivariance assumption.  We will pursue these questions in future work.

\medskip
Finally, if we are willing to relax certain conditions on the output, namely countable valence and discreteness, then we can arrange for our construction to be completely equivariant, as described in Theorem \ref{thmi:web graph main}.  One can think of that graph $\BX$ as the geodesic completion of $\calX$.  It is built by the same method as the discrete web graphs above, but instead one uses every possible $C$-rough geodesic for every pair of points in $\calX$.  Even for $\R^2$, the resulting object has edges of arbitrarily small length and uncountable valence at each vertex, making it much less tame than the already fairly busy web graphs discussed above.  Nonetheless, both of the equivariant constructions above (Theorems \ref{thmi:web graph, detailed} and \ref{thmi:web graph main}) are sufficient for the growth-related applications that we discuss in Subsection \ref{subsec:growth intro} below.

\subsubsection{Example: Web graphs for $\mathbb{R}^2$ and $\mathbb{Z}^2$}
    Whenever $\calX$ is geodesic, there is a natural map from any web graph to $\calX$ which sends edges to geodesics and realizes the rough isometry $\hX \to \calX$.  In the case of a standard lattice action of $\mathbb{Z}^2$ on $\mathbb{R}^2$, the image contains every line from  $(0,0)$ to every integer lattice point.  Hence the image is a dense subset of $\mathbb{R}^2$.  However, it is not surjective since one can show that every point $(x,y)$ in the image has the property that $\frac{x}{y}$ is a rational number; see Proposition \ref{prop:rational}.  Hence points like $(\pi,\pi^2)$ are not in the image.  Moreover, every point in the image has a countable fiber.
    
    On the other hand, the image in $\mathbb{R}^2$ of the space $\BX$ for $\mathbb{R}^2$ is surjective, with every point having an uncountable fiber.

\subsection{Applications to the space of geometric structures}\label{subsec:D(G) applications}

Our web graph construction has some interesting applications to the space of geometric actions $\calD(G)$ as studied by Furman \cite{furman2002coarse}, Reyes \cite{reyes2022space} and Cantrell--Reyes \cite{cantrell2025manhattan} for hyperbolic groups and later generalized by Ding--Martinez-Granado--Zalloum \cite{DDZ} to allow for more general groups.

Given a finitely generated group $G$, the space $\calD(G)$ is the space of all proper cobounded actions of $G$ on roughly geodesic metric spaces up to a \emph{weakly equivariant rough similarity}\footnote{The formulation here, which is more convenient for us, is equivalent to the more standard condition from \cite{reyes2022space,DDZ}, which does not assume the existence of a map; see Lemma \ref{lem:rough similarity, map}.}, i.e. two spaces $(\calX,d_{\calX})\sim (\calY,d_{\calY})$ are equivalent when there exists a map $\phi:\calX \to \calY$ and positive constants $A,B>0$ so that for all $a,b \in \calX$ and $g\in G$ we have $|Ad_{\calX}(a,g \cdot b) - d_{\calY}(\phi(a), g \cdot \phi(b))|<B$.

We note that, in practice, defining $\calD(G)$ in terms of actions on roughly geodesic spaces is unavoidable, even in the hyperbolic setting \cite{reyes2022space,cantrell2025manhattan}.

Rough similarities are compositions of metric scalings and rough isometries (Lemma \ref{lem:rough sim decomp}), and in particular $G$-equivariant rough isometries are weakly $G$-equivariant rough similarities (Lemma \ref{lem:rough iso to rough similar}).  Hence we immediately obtain that every point of $\calD(G)$ admits a graphical representative:

\begin{cori}\label{cor:space of metrics}
    For any finitely-generated group $G$, every point $(X,d) \in \calD(G)$ admits a geodesic graph representative $(\hX, \widehat{d})$ which is roughly isometric to $(X,d)$.
\end{cori}

We record the following theorem, which follows from Theorem \ref{thm:asymp CAT(0) qi invariant}, Propositions \ref{prop:coarsely helly} and \ref{prop:Morse implies contracting under qi}, and Lemma \ref{lem:relative_growth_almost_isometries}, respectively.  It gives further content to Corollary \ref{cor:space of metrics}:

\begin{thmi}\label{thmi:transfer}
    The following properties are preserved by rough similarities:
    \begin{enumerate}
        \item Being asymptotically CAT(0),
        \item Coarse injectivity,
        \item Morse (resp. stable) subsets are strongly contracting,
        \item Relative growth gaps of group actions (when the rough similarly is weakly equivariant).
    \end{enumerate}
\end{thmi}

Notably, none of these properties is generally an invariant of quasi-isometries with a nontrivial multiplicative constant, at least outside of special settings, e.g. hyperbolic spaces.  Moreover, certain points of $\calD(G)$ may satisfy special properties (such as those above), though not every point need to \cite{RV18}.  However, Theorem \ref{thmi:transfer} says that those points in $\calD(G)$ satisfying these special properties do so independently of the chosen representative.  Finally, items (1)--(3) are ``local'' rough invariants, as we (and \cite{DMS_FJ} for (1)) establish them for LQC spaces by using local cubical approximations for sets of boundedly many points.

\subsection{Growth-related applications} \label{subsec:growth intro}

We begin this subsection with a caveat related to Corollary \ref{cori:growth tightness}.  Corollaries and \ref{cor:exponential convergence, intro} and \ref{cori:quasiconvex} are not effected by this issue.

\begin{remark}[A gap around growth tightness statements] \label{rem:growth gap gap}
    There is a gap in the literature around growth tightness statements.  The results, as stated, from \cite{arzhantseva2015growth} that we and \cite{sisto2024morse, DDZ} utilize for Corollary \ref{cori:growth tightness} below requires a geometric action on a \emph{proper} geodesic space.  However, neither our $d_p$ metrics nor the injective metrics from \cite{HHP, Petyt_quasicube} are known to satisfy this property.  Zalloum assured us that the assumption that the metric space be proper is not necessary, and further discussion with Cashen confirmed as much.  Nonetheless, a proof that \cite[Theorem 6.3]{arzhantseva2015growth} does not require properness does not currently exist in the literature.  Hence Corollary \ref{cori:growth tightness} is modulo this caveat.
\end{remark}

It was a long-standing conjecture of Thurston \cite[Theorem 3.15]{farb2006some}, recently proven by Choi \cite{choi2025counting} (building on \cite{choi2024pseudo, DDZ}), that the collection of pseudo-Anosov element $\mathrm{PA} \subset \MCG(S)$ in the mapping class group are asymptotically generic in metric balls $B_S(e,n)$ about the identity in the Cayley graph of any finite generating set $S$ in the following sense:
$$\lim_{n \to \infty} \frac{\#\left(\mathrm{PA} \cap B_S(e, n)\right)}{\#B_S(e,n)} =1.$$

Choi's work necessarily does not utilize the strong contraction property, as not all pseudo-Anosovs are strongly contracting in every word metric \cite{RV18}.  We note that a more refined version of the analogous limit in Teichm\"uller space with the Teichm\"uller metric is due to Maher \cite{maher2010asymptotics}, see also \cite{eskin2008counting, athreya2012lattice}. 

\smallskip
However, the fact that pseudo-Anosovs are strongly contracting (Theorem \ref{thmi:contracting}) in our $d_1,d_2,d_{\infty}$ metrics allows us to prove that the convergence above happens exponentially quickly, as Ding--Mart\'inez-Granado--Zalloum \cite{DDZ} do for the coarsely injective metrics on $\MCG(S)$ constructed in \cite{HHP,petyt2024constructing}.  Notably, Ding--Yang \cite{ding2026growth} recently proved exponential convergence for word metrics on acylindrically hyperbolic groups with at least two elements, vastly generalizing and strengthening Choi's result.

\smallskip

We now formalize this notion of exponential convergence.  For this discussion, we need the following definition:

\begin{definition}\label{defn:growth exponent}
    Let $G$ be a group acting properly on a metric space $(\calX, d)$ and $A\subset G$. The \textbf{\em critical exponent} of the action of $A$ on $(\calX, d)$ is 
    $$\omega_A(d):=\displaystyle\limsup_{r\to\infty}\frac{\log\#\{a\in A\mid d(x, ax)\leq r\}}{r}$$
    for some (any) fixed $x\in \calX$.
\end{definition}

The following is a consequence of Theorem \ref{thmi:contracting}, Theorem \ref{thmi:web graph main}, \cite[Proposition 1.3]{DDZ}, and \cite[Theorem A]{yang2020genericity}; see Corollary \ref{cor:consequencesDMGZ}.  In the statement, we let $\mathrm{Red} \subset \MCG(S)$ denote the set of non-Morse elements of $\MCG(S)$, i.e. the set of reducible and torsion elements.

\begin{cori} \label{cor:exponential convergence, intro}
    We have $\omega_{\mathrm{Red}}<\omega_{\MCG(S)}$ with respect to the metric $d_p$ on $\MCG(S)$ for $p \in \{1,2,\infty\}$.  Hence 
    $$\lim_{n \to \infty} \frac{\#\left(\mathrm{PA} \cap B_p(e, n)\right)}{\#B_p(e,n)}=1$$
    happens exponentially quickly.
\end{cori}

The above statement holds when replacing $\MCG(S)$ with any LQC group $G$ with at least two Morse elements and $\mathrm{Red}$ with the collection of non-Morse elements. 

\smallskip

We note that Corollary \ref{cor:exponential convergence, intro} plus \cite[Theorem A]{DDZ} would allow us to produce word metrics on $\MCG(S)$ which converge in an appropriate sense to the $d_p$ metrics.  These word metrics inherit this growth gap for the set of non-pseudo-Anosov elements; see \cite[Theorem B]{DDZ} for a formal statement.  However, recent work of Ding--Yang \cite{ding2026growth} recovers Corollary \ref{cor:exponential convergence, intro} for every word metric on $\MCG(S)$ and every LQC group with at least two Morse elements, more generally.

\medskip

Another application of Theorem \ref{thmi:contracting} is towards the growth of infinite-index quasiconvex subgroups, using work of Legaspi \cite{legaspi2024growth}.  The following result, which is an analogue of \cite[Theorem I]{sisto2024morse} for coarsely injective metrics, says that the relative growth rate of such subgroups is strictly smaller than growth rate of the ambient group.  It is also related to \cite[Theorem A]{cordes2022regularity} for stable subgroups of Morse local-to-global groups, e.g. convex cocompact subgroups of $\MCG(S)$.

\begin{cori}\label{cori:quasiconvex}
    Let $p\in\{1, 2, \infty\}$. Let $G$ be a group acting properly on an LQC space $(\calX, d_p)$ with a Morse element, and assume $G$ is not virtually cyclic. If $H<G$ is an infinite-index quasi-convex subgroup, then $\omega_H(d_p) < \omega_G(d_p)$.
\end{cori}

Our last application of Theorem \ref{thmi:contracting} (modulo the caveat in Remark \ref{rem:growth gap gap}) is towards \emph{growth tightness} in the sense of Arzhantseva and Lysenok \cite{arzhantseva2002growth}, which was subsequently studied in many contexts \cite{sambusetti2002growth,dal2011growth, yang2014growth, DDZ}), including the action of $\MCG(S)$ on Teichm\"uller space.  The idea is that for any normal subgroup $H < G$ and some proper action on a geodesic space $\calX$, one compares the  growth rates $\omega_G$ and $\omega_{G/H}$.  A group $G$ is \emph{growth tight} when $\omega_G > \omega_{G/H}$ for every infinite normal subgroup $H<G$.  Sisto--Zalloum \cite[Theorem E]{sisto2024morse} previously showed growth tightness for $\MCG(S)$ with respect the coarsely injective metrics from \cite{HHP,petyt2024constructing}.

Combining Theorem \ref{thmi:contracting} and Theorem \ref{thmi:web graph main} with work of Arzhanteva--Cashen--Tao \cite{arzhantseva2015growth} yields:

\begin{cori}\label{cori:growth tightness}
    $\MCG(S)$ is growth tight with respect to the $d_p$ metric for $p \in \{1,2,\infty\}$.
\end{cori}

We note that, as above, we could utilize \cite[Theorem C']{DDZ} to construct sequences of word metrics converging to these $d_p$ metrics which would eventually be growth tight, but \cite{ding2026growth} once again implies growth tightness for word metrics on acylindrically hyperbolic groups with at least two Morse elements.

\begin{remark}
    It is an interesting question whether one can use the techniques from \cite{DDZ} to transfer the exponential convergence and growth tightness results for all word metrics from \cite{ding2026growth} to any geometric action.  It is not clear to us at the moment whether this is possible, though we would not be surprised to learn that exponential genericity and growth tightness hold for every geometric action.
\end{remark}

\subsection{Outline of the paper}

In Section \ref{sec:LQC}, we introduce the framework of locally quasi-cubical spaces and their quasi-cubical metrics, including the necessary background on CAT(0) cube complexes and coarse median spaces.  In Section \ref{sec:coarse helly}, we prove that LQC spaces with the $d_{\infty}$ metric are coarsely injective.  In Section \ref{sec:strongly contracting}, we prove Theorem \ref{thmi:contracting}, namely that stable subsets (and hence Morse quasi-geodesics) are strongly contracting with respect to the $d_1,d_2,d_{\infty}$ metrics.  In Section \ref{sec:graph models}, we describe our web graph construction and prove Theorems \ref{thmi:web graph, detailed} and \ref{thmi:web graph no group}.  In Section \ref{sec:rough similarity transfer}, we prove Theorem \ref{thmi:transfer}.  Finally, in Section \ref{sec:applications} we deduce our growth-related results (modulo the caveat in Remark \ref{rem:growth gap gap}).

\subsection*{Acknowledgements}

The authors would like to thank Alessandro Sisto for influential conversations early on.  We would also like thank Chris Cashen, Sisto, Wenyuan Yang, and Zalloum for discussions leading to Remark \ref{rem:growth gap gap}.  Thanks also to Mark Hagen, Harry Petyt, Sisto, and Zalloum for useful feedback on an earlier version of the paper.  Special thanks especially to Petyt+Sisto and Zalloum for encouraging us to prove more general versions of Theorems \ref{thmi:web graph main} and \ref{thmi:transfer} respectively.  Durham was partially supported by NSF CAREER DMS-2441982.  

\subsection*{AI Disclosure}
No AI was used for any part of this work.

\section{Locally quasi-cubical spaces} \label{sec:LQC}

In this section, we formalize our notions of local quasi-cubical spaces and groups, which generalize some properties established for colorable hierarchically hyperbolic spaces in \cite{DMS_FJ} to the setting of coarse median spaces.  The definitions are an abstraction of the stablized cubical approximation techniques in \cite{DMS_FJ} and build on various related notions in \cite{HHS_quasi,Bow:cubulation,DMS_bary, DZ22, Dur_infcube, petyt2024constructing, Dur_stableinterval}.

\begin{remark}[Colorable HHSes]\label{rem:colorable}
    Colorability is a technical requirement that one can make of a hierarchically hyperbolic structure on a space or group.  While non-colorable HHSes exist \cite{Hagen:non-col}, Hagen's examples are CAT(0) cubical groups, and the only known non-cubical examples are artificially constructed from these (e.g., via free products).  In particular, every known hierarchically hyperbolic space and group is quasi-cubical and every natural HHS is LQC, including mapping class groups and Teichm\"uller spaces of finite-type surfaces.
\end{remark}

Roughly speaking, a locally quasi-cubical space is locally modeled by CAT(0) cube complexes in the same way that Gromov hyperbolic spaces are modeled by simplicial trees, where changing the local picture results in carefully controlled changes in the models.  In order to make this precise, we need some background.

\subsection{Notation}\label{subsec:notation}

We use the notation $\overset{+}{\asymp}$ to mean ``equal up to uniform additive constants'', i.e. depending only on the ambient setup.  We will make this dependency clear when necessary.

\subsection{CAT(0) cube complexes}\label{subsec:CCC}

In this subsection, we briefly explain some basic notions about CAT(0) cube complexes; see \cite{Sageev:pcmi, schwer2324cat} for more background.

A \emph{cube complex} is a CW complex obtained by gluing unit Euclidean cubes of varying dimension along their faces by isometries.  The \emph{dimension} of $\calQ$ is the maximal dimension of a cube in $\calQ$. If $\mathrm{dim} \hspace{.05in} \calQ = \infty,$ is there is no maximum.

Given such a complex $\calQ$ and any $1 \leq p \leq \infty$, one can induce an $\ell^p$-metric $d^p_{\calQ}$ on $\calQ$ by taking the $\ell^p$-metric on each cube and then extending to $\calQ$ in the standard fashion (see e.g. \cite[Notation 4.30]{schwer2324cat}).  If $\calQ$ is finite dimensional and $p\neq q$, then $d^p_{\calQ}$ and $d^q_{\calQ}$ are quasi-isometric metrics on $\calQ$, with quality only depending on $p,q$ and the dimension of $\calQ$.  We say $\calQ$ is CAT(0) when it admits a CAT(0) metric, and in practice this is the $\ell^2$-metric.

A \emph{hyperplane} in a CAT(0) cube complex $\calQ$ is a connected subspace whose intersection with each cube $\sigma = [0,1]^{n}$ is either empty or the subspace obtained by restricting exactly one coordinate to $\frac{1}{2}$.  In particular, every hyperplane partitions $\calQ$.  Note that when $a,b \in \calQ^{(0)}$, we have that $d^1_{\calQ}(a,b)$ is the the number of hyperplanes separating $a$ from $b$.  We call any $\ell^1$-geodesic between such $a,b$ that is contained in $\calQ^{(1)}$ a \emph{combinatorial geodesic}. 

The collection of hyperplanes $\calH$ gives $\calQ$ the structure of a \emph{wallspace} $(\calQ, \calH)$ in the sense of \cite{haglund1998simplicite, hruska2014finiteness}.  Every wallspace has an associated \emph{dual} CAT(0) cube complex \cite{Sageev:cubulation}, obtained by taking coherent collections of orientations of walls.  In this case, the dual cube complex to the wallspace $(\calQ, \calH)$ is $\calQ$.

Given a CAT(0) cube complex $\calQ$ with hyperplanes $\calH$, a \emph{hyperplane deletion map} (also called a restriction quotient \cite{CapraceSageev}), is obtained by removing a collection $J \subset \calH$ and taking the dual, i.e. $q:\calQ \to \mathrm{dual}(\calQ, \calH - J)$.  The quotient object is again a CAT(0) cube complex, and if $|J|<\infty$ and $\mathrm{dim} \hspace{.05in} \calQ < \infty$, then the map $q$ is a $(1,C)$-quasiisometry with respect to any $\ell^p$-metric, with $C$ depending on $|J|,p$, and the dimension of $\calQ$.  

Given a CAT(0) cube complex $\calQ$, there is a \emph{median map} $\mm:(\calQ^{(0)})^3 \to \calQ^{(0)}$, which can be defined as follows.  Given three vertices $a,b,c \in \calQ^{(0)}$, we define $\mm(a,b,c)$ to be the unique vertex of $\calQ$ obtained by orienting every hyperplane $h$ towards the side of $h$ containing at least two of $a,b,c$.  We call $\mm(a,b,c)$ the \emph{median} of $a,b,c$.  Alternatively, $\mm(a,b,c)$ is the unique vertex which lies on combinatorial geodesics between each of $(a,b)$, $(b,c)$, and $(a,c)$.

The dual cube complex construction has an interpretation in terms of medians: the dual $1$-complex to any wallspace is a median graph \cite{chatterji2005wall, Nica}, and every median graph is the $1$-skeleton of a uniquely determined CAT(0) cube complex \cite{chepoi2000graphs}.

\subsection{Strongly coarse median spaces} \label{subsec:strong coarse median}

Coarse median spaces were introduced by Bowditch \cite{Bow:coarse_median} as simultaneous generalizations of hyperbolic spaces and CAT(0) cube complexes.  Notably, every hierarchically hyperbolic space (HHS) is coarse median \cite{HHS_II}.

\smallskip

Let $(\calX,\mm)$ be a quasigeodesic space with a ternary operator $\mm:\calX^3 \to \calX$.  We say that a subspace $Y \subset \calX$ is \emph{$k$-coarsely convex} if for any $a,b\in Y$ and $x \in \calX$, we have $\mm(a,b,x) \in \calN_k(Y)$.  Given another such space $(\calZ, \mm')$, we say a map $f:\calX \to \calZ$ is $k$-\emph{quasimedian} (or $k$-\emph{median}) if 
$$d_{\calZ}\left(f(\mm(a,b,c)), \mm'(f(a),f(b),f(c)\right)<k$$ for all $a,b,c \in \calX.$

\smallskip
The following definition is a strong version of the coarse median property.  It extracts the cubical model technology from \cite{HHS_quasi, Dur_infcube} from the setting of HHSes and Bowditch's coarse median version in \cite{Bow:cubulation}.  It was first studied at this level of abstraction in \cite{DZ22}, though we will use the formulation from Petyt--Zalloum \cite[Section 7]{petyt2024constructing}.

Roughly, coarse median spaces admit a combinatorial structure for triples of points that is coarsely encoded by a family of CAT(0) cube complexes.  On the other hand, \emph{strong coarse median spaces}, as in the following definition, require that these cube complexes additionally encode a wealth of metric data about the space related to any finite collection of points.

\begin{definition}\label{defn:strong coarse median}
    Given a quasigeodesic space $\calX$ with a ternary operator $\mm$ and a constant $r>0$, we call $(\calX, \mm)$ a \textbf{\em strong coarse median space} of \textbf{\em rank} $r$ if there exists a non-decreasing function $\kappa$ with the following properties.
    \begin{enumerate}
        \item $\mm$ is $\kappa(1)$-coarsely Lipschitz in each coordinate.
        \item For each finite subset $F \subset \calX$, there is a CAT(0) cube complex $\calQ_F$ of dimension at most $r$ and maps $\Phi_F:\calQ_F \to \calX$ and $\Psi:F \to \calQ_F$ so that
        \begin{enumerate}
            \item $\Phi_F$ is a $\kappa(|F|)$-quasimedian $\kappa(|F|)$-quasiisometric embedding,
            \item $\calQ_F$ is the combinatorial convex hull of $\Psi(F)$,
            \item $\Phi_F(\calQ_F)$ is $\kappa(|F|)$-coarsely convex,
            \item $d_{\calX}(f, \Phi_F(\Psi(f))<\kappa(|F|)$ for all $f \in F$.
        \end{enumerate}
    \end{enumerate}
\end{definition}

When we refer to a strong coarse median structure on a space $\calX$, we are referring to the above collection of cube complexes and maps.

Importantly, one can say more about the map $\Psi$ using the notion of a median hull, as studied in \cite[Section 6]{Bow:cubulation}.

\begin{definition}[Median hull] \label{defn:median hull}
Given a subset $A \subset \calX$ in a strong coarse median space of rank $r$, the \emph{join} of $A$ is $J(A) = \{\mm(a,b,x)| a,b \in A, x \in \calX\}$.  The \textbf{\emph{median hull}} of $A$ is inductively defined as $\hull_{\calX}(A) = J^r(A) = \{\mm(a,b,x)| a,b \in J^{r-1}(A), x \in \calX\}$.
\end{definition}

Median hulls satisfy the following more general convexity property, which will be used later in Theorem \ref{thm:median convex}:

\begin{definition}[Median convexity]\label{defn:median convexity}
    We say a subset $B \subset \calX$ of a coarse median space is \textbf{median quasi-convex} if there exists $K>0$ so that for any $a \in \calX - B$ and $b,c \in B$, we have $\mm(a,b,c) \in \calN_K(B)$.
\end{definition}

It follows from Definition \ref{defn:strong coarse median} that when $F \subset \calX$ is finite, then $\Phi_F(\calQ_F)$ lies at uniform Hausdorff distance from $\hull_{\calX}(F)$.  Thus by increasing $\kappa$ a controlled amount, we can extend $\Psi:F \to \calQ_F$ in Definition \ref{defn:strong coarse median} to a $\kappa(|F|)$-quasimedian $\kappa(|F|)$-quasiisometry $\Psi_F:\hull_{\calX}(F) \to \calQ_F$, so that $\Psi_F$ and $\Phi_F$ are $\kappa(|F|)$-quasi-inverses. Given any finite subset $F \subset \calX$ of a strong coarse median space, we will often refer to $(\calQ_F, \Phi_F, \Psi_F)$ as a \textbf{cubical model} for $\hull_{\calX}(F)$.

\smallskip

Finally, we make one last basic observation:

\begin{lemma}\label{lem:qg connected}
   Any pair of points $a,b \in \calX$ in a strong coarse median space is connected by a (discrete) median quasi-geodesic of uniform quality.  Any such uniformly median quasigeodesic lies uniformly close to $\hull_{\calX}(a,b)$.
\end{lemma}

\begin{proof}
    Given $a,b\in\calX$, set $F = \{a,b\}$.  Let $q$ be any combinatorial geodesic in $\calQ_F$ between $\Psi_F(a)$ and $\Psi_F(b)$ (which is necessarily $0$-median). The image $\Phi_F(q)$ in $\calX$ is a uniform median quasigeodesic between $\Phi_F(\Psi_F(a))$ and $\Phi_F(\Psi_F(b))$, and these points are uniformly close to $a$ and $b$, respectively.  For the second statement, if $\gamma$ is such a uniformly median quasigeodesic and $x \in \gamma$, then $\mm(a,x,b) \in \hull_{\calX}(a,b)$ by definition while also being uniformly close to $\gamma$, completing the proof.
\end{proof}

\subsection{Locally quasicubical spaces}\label{subsec:LQC defined}

In this subsection, we abstract the setup of \cite[Theorem 2.1]{DMS_FJ} to the coarse median setting.  It is a powerful strengthening of the strong coarse median property, which we call \textbf{local quasicubicality}.  Roughly speaking, in a locally quasicubical space, one can compare cubical models for overlapping sets of points, like an atlas of charts on a manifold, where the transition maps are cubical rough isomorphisms.  For our purposes, this property is most useful when the finite sets are nested.

For the setup, observe that if $\calX$ is strong coarse median and $F \subset F' \subset \calX$ are finite, then $\hull_{\calX}(F) \subset \hull_{\calX}(F')$ by definition.  Moreover, the map \newline $\Psi_{F'}\circ \Phi_F: \calQ_F \to \calQ_{F'}$ is a $(\kappa(|F'|), \kappa(|F'|))$-quasiisometric embedding.    One of the main upshots of the next definition is upgrading this map to a $(1, \kappa(|F'|))$-quasiisometric embedding.

\begin{definition}[Local quasicubicality]\label{defn:LQC}
    Let $(\calX, \mm)$ be a strong coarse median space with an action of a group $G$ by median-preserving isometries.  We say $(\calX,\mm)$ is $G$-\textbf{\em locally quasicubical} ($G$-LQC) if whenever $F, F'\subseteq {\calX}$ are finite subsets with $gF\subseteq F'$ for some $g\in G$, there exists a non-decreasing function $\eta$ so that the following hold.
    
    Choose any map $\iota_F: F\rightarrow F'$ such that $d_{\calX}(\iota_F(f), gf)\leq 1$ for all $f\in F$.  There are CAT(0) cube complexes $\mathcal{R}_F$, $\mathcal{R}_{F'}$ which fit into a diagram

 \begin{equation}\label{eq:Phi diagram}
   \begin{tikzcd}[ampersand replacement=\&]
      F\arrow[r,"\psi_{F}"]\arrow[dddd,"\iota_F" left] \&\calQ_{F} \arrow[ddr,"g\circ\Phi_{F}"] \arrow[d,"\eta" left] \&  \\
         \& \mathcal R_F  \arrow[dr,"\Phi_0" below]\arrow[dd,"\theta" left] \& \\
      \& \& \calX \\    
      \& \mathcal R_{F'} \arrow[ur,"\Phi'_0"] \& \\
      F'\arrow[r,"\psi_{F'}"]\&\calQ_{F'}\arrow[uur,"\ \ \ \Phi_{F'}" below] \arrow[u,"\eta'"] \& \\
   \end{tikzcd}
  \end{equation}

    \noindent which commutes up to error at most $K = \eta(|F'|)$, where $\theta$ is a convex embedding, $\Phi_0$ and $\Phi_0'$ are $K$-median $(K, K)$ quasi-isometric embeddings, and $\eta$ and $\eta'$ are hyperplane deletion maps that delete at most $K$ hyperplanes.  The left side commutes exactly, that is, $\theta\circ\eta\circ\psi_F=\eta'\circ\psi_{F'}\circ\iota_F.$ Finally, $\theta$ is an isomorphism if $d_{\calX}^{\mathrm{Haus}}(gF, F')\leq 1$.
\end{definition}

Notably, the maps $\Phi_F, \Psi_F$ in Definition \ref{defn:LQC} are the cubical model maps from Definition \ref{defn:strong coarse median}, now endowed with extra structure.

\smallskip
It follows from \cite[Theorem 2.1]{DMS_FJ} that colorable HHSes are locally quasi-cubical in the above sense.

\subsection{Quasi-cubical metrics}\label{subsec:cubical metrics}

For our current purposes, the main upshot of Definition \ref{defn:LQC} is that it allows us to build new metrics on any LQC space.  While we will not need to understand the details of the construction of these metrics, we include them for clarity of the exposition, see \cite[Section 2]{DMS_FJ}.
\smallskip

Let $(\calX, \mm)$ be a $G$-LQC space.  For any $1 \leq p \leq \infty$ and $F= \{x,y\} \subset \calX$, define
$$\hd_p(x,y) = d^p_{\calQ_{x,y}}\left(\psi_F(x), \psi_F(y)\right).$$

That is, $\hd_p(x,y)$ is the $\ell^p$-distance between $x,y$ in the cubical model $\calQ_F = \calQ_{\{x,y\}}$.  Note that $\hd_p$ need not be a metric, since it need not distinguish points nor necessarily satisfy the triangle  inequality.    In fact, the LQC property allows us to resolve these issues by adding a bounded constant.  Adding a  constant for distinct inputs clearly distinguishes points.  While a bit more subtle, the constant also allows us to absorb the error built up in a triangle inequality computation: Given $a,b,c \in \calX$ in a LQC space, one can compare distances in $\calQ_{a,b}, \calQ_{a,c}, \calQ_{b,c}$ (which are used to define $\hd_p$) with those in $\calQ_{a,b,c}$.  The LQC property says that, up to deleting boundedly-many hyperplanes, one gets a convex embedding $\calQ_{a,b} \to \calQ_{a,b,c}$ (and similarly for $a,c$ and $b,c$).  Since bounded hyperplane deletions change each $\ell^p$ metric by a bounded additive amount, each function $\hd_p$ satisfies the triangle inequality up to a bounded additive error.  Adding the error resolves the triangle inequality issue.

The following theorem records this fact along with some key properties; see \cite[Proposition 3.11]{DMS_FJ} for the proof.  We call these metrics \textbf{quasi-cubical metrics}.

\begin{thm}\label{thm:dp-properties}
    For any $G$-LQC space $\calX$ and any $1 \leq p \leq \infty$, there exists a constant $C = C(p, \calX)>0$ and a metric $d_p$ on $\calX$ defined by

$$d_p(x,y) = \begin{cases}
0 & \textrm{if } x = y\\
\sup_{g\in G} \hspace{.05in} \hat{d}_p(gx,gy) + C & \textrm{if } x \neq y.
\end{cases}
$$
and satisfying the following properties:
    
    \begin{enumerate}
        \item $G$ acts on $(\calX, d_p)$ by isometries and the identity map $\id_{\calX}:({\calX}, d_p)\rightarrow ({\calX}, d)$ is a $G$-equivariant $(C, C)$-quasi-isometry.
        \item Any two points of ${\calX}$ are joined by a $C$-median $(1, C)$-quasigeodesic with respect to $d_p$.
        \item For any finite subset $F \subset \calX$,  the model maps $\Phi_F: (\mathcal{Q}_F, d^p_{\mathcal{Q}_F})\rightarrow (\hull_{\calX}(F), d_p)$ and $\Psi_F: (\hull_{\calX}(F), d_p) \rightarrow (\mathcal{Q}_F, d^p_{\mathcal{Q}_F})$ are a $C$-median $(1, C)$ quasi-isometries which are $C$-coarse inverses of each other, for $C = C(|F|, \calX)>0$.  In particular, if $a,b \in F$, then
        $$|d_p(a,b) - d^p_{\calQ_F}(\psi_F(a), \psi_F(b))| < C.$$
        
    \end{enumerate}

\end{thm}

We note that, in the above, the only dependence of $C$ on $p$ is item (1).

\smallskip

Items (1) and (2) are basic desirable properties, but (3) is crucial for us.  It says that if we want to study metric and median properties of a finite subset $F$ (and its median hull), we can always pass to a CAT(0) cube complex and only pay a bounded additive error depending on the size of $F$.  In particular, one gets a uniform error when one can control the size of $F$, as we are able to do throughout this article.

\subsection{Asymptotic cones}\label{subsec:asymptotic-cones background}

Intuitively, an asymptotic cone of a metric space is a way of viewing the space from infinity.  More concretely, an asymptotic cone of a metric space $(X, d)$ is a new metric space where the points in the space are certain sequences of points in $X$ and the distance between sequences is defined using ultrafilter limits. A fact that will be used in the paper is that the asymptotic cones of $(k, C)$-quasiisometric spaces are $k$-biLipschitz equivalent, so in particular, roughly isometric spaces have isometric asymptotic cones (see \cite[Lemma 4]{Kar_asymp} or \cite[Lemma 7.69]{drutu2026geometric} for a proof of this fact).  See \cite{van1984gromov} and \cite[Chapter 7]{drutu2026geometric} for more background on asymptotic cones.

\smallskip

Let $(X, d)$ be a metric space and $\{\go_n\}_{n\in \N}$ a sequence of points in $X$.  Let $\{\lambda_n\}_{n\in \N}$ be a sequence of scaling factors satisfying $\displaystyle\lim_{i\to\infty} \lambda_n = \infty$, and let $\omega$ be a nonprincipal ultrafilter on $\N$.  The asymptotic cone of $(X, d)$, denoted $\mathrm{Con}^{\omega}(X, (\go_n), \frac{d}{\lambda_n}),$ is defined as follows:
\begin{itemize}
    \item Points in $\mathrm{Con}^{\omega}(X, (\go_n), \frac{d}{\lambda_n})$ are equivalence classes of sequences ${x_n}$ of points in $X$ such that $\frac{d(\go_n, x_n)}{\lambda_n}$ is bounded;
    \item The distance between equivalence classes of sequences described above is $d_\omega(\{x_n\}, \{y_n\})=\displaystyle\lim_\omega \frac{d(x_n, y_n)}{\lambda_n}$;
    \item Two sequences $\{x_n\}$ and $\{y_n\}$ are equivalent if $d_\omega(\{x_n\}, \{y_n\})=0.$
\end{itemize}

\section{Coarse injectivity of $d_{\infty}$}\label{sec:coarse helly}

The goal of this section is to prove the following theorem:

\begin{thm}\label{thm:median convex}
    Let $\calX$ be a LQC space. Then $d_{\infty}$-metric balls are median quasi-convex.
\end{thm}

We before proceeding with the proof, we record the following corollary:

\begin{cor}\label{cor:d_inf_injective}
    For any colorable HHS $\calX$, the $d_{\infty}$ metric is coarsely injective.
\end{cor}

\begin{proof}
    By \cite[Subsection 3.3]{chalopin2025helly}, it suffices to show that $d_{\infty}$ satisfies the coarse Helly property, since a space being coarsely dense in its injective hull is equivalent to being coarsely injective.  Since metric balls in $d_{\infty}$ are median quasiconvex by Theorem \ref{thm:median convex} and hence hierarchically quasiconvex via \cite[Proposition 5.11]{russell2023convexity}, coarse Helly-ness and hence coarse injectivity follow from \cite[Theorem 3.5]{HHP}.
\end{proof}

\subsection{Supporting lemmas}

The proof of Theorem \ref{thm:median convex} is relatively straight forward, but it requires a couple of supporting lemmas about cube complexes that are likely well-known to experts.  We include their proofs for completeness and future citations.

\begin{lemma}\label{lemma:linf_implies_l1}
    Let $\calQ$ be a CAT(0) cube complex. Any $\ell^\infty$ ball centered at a vertex $p\in \calQ$ is $\ell^1$-convex. 
\end{lemma}

\begin{proof}
    Let $B_R(p)\subset\calQ$ be an $\ell^{\infty}$ ball of radius $R$ centered at a point $p\in\calQ$ and let $\gamma$ be a path from $x\in B_R(p)$ to $y\in B_R(p)$.  Suppose that $\gamma$ exits $B_R(p)$.  We will show that $\gamma$ is not an $\ell^1$-geodesic.  
    
    Let $q \in \gamma$ be a point along $\gamma$ of maximal distance to $B_R(p)$, say $\epsilon>0$.  Consider the infinite sequence $\calQ\subset \calQ_1\subset\calQ_2\subset\ldots\calQ_i\subset\ldots$ of cubical subdivisions of $\calQ$ \cite[Definition 2.4]{haglund2023isometries}. The subdivision process preserves the property of being an $\ell^1$-geodesic since $\ell^1$-geodesics are precisely the median paths and medians are preserved by cubical subdivisions \cite[Subsection 2.1.6]{fioravanti2021deforming}.
    
    Since the distances double with each subdivision but the dimension of the ambient cube complex does not, there is an index $n<\infty$ such that for all $i\geq n$, there is a hyperplane $h$ of $\calQ_i$ crossed by $\gamma$ which contains $x$ and $B_R(p)$ in one of its half-spaces.  In particular, $\gamma$ must cross $h$ twice, meaning that it is not an $\ell^1$ geodesic in $\calQ_i$, and hence could not have been an $\ell^1$-geodesic in $\calQ$.  This completes the proof. 
\end{proof}

\begin{lemma}\label{lemma:l1_implies_median}
    Suppose a subcomplex $Y$ of a CAT(0) cube complex $\calQ$ is $\ell^1$-convex.  Then $Y$ is median-convex.
\end{lemma}

\begin{proof}
Let $Y\subset\calQ$ be $\ell^1$-convex, and let $a, b\in Y$ and $x\in\calQ$. Let $\mm:\calQ^3\rightarrow\calQ$ be the median map for $\calQ$. Recall that, for any $x, y, z\in \calQ^{(0)}$ and hyperplane $h$ of $\calQ$, $\mm(x, y, z)$ is contained in the halfspace bounded by $h$ containing the majority of the points in $\{x, y, z\}$. Let $p_1$ be an $\ell^1$-geodesic from $a$ to $\mm(a,b,x)$ and $p_2$ an $\ell^1$-geodesic from $\mm(a,b,x)$ to $b$, with both being reduced edge paths in the $1$-skeleton of $\calQ$. 

We claim that the union $p$ of $p_1$ and $p_2$ is an $\ell^1$-geodesic.  It suffices to prove that $p$ crosses every hyperplane at most once \cite[Proposition 5.5]{farley2016proof}.  Suppose toward a contradiction that $p$ crosses some hyperplane $h$ of $\calQ$ at least twice. Then $p_1$ and $p_2$ both cross $h$, as neither $p_1$ nor $p_2$ crosses any hyperplane twice. This implies that $a$ and $b$ are both in the halfspace of $h$ not containing $\mm(a, b, x)$, a contradiction. So $p$ is an $\ell^1$-geodesic which is contained in $Y$ by convexity, implying $\mm(a,b,x) \in Y$.
\end{proof}

\subsection{Proof of Theorem \ref{thm:median convex}}

Before proceeding with the proof, we recall the relevant definition from \cite[Subsection 3.3]{chalopin2025helly}:

\begin{definition}\label{defn:coarsely Helly}
   A metric space $\calX$ is $R$-\emph{\textbf{coarsely Helly}} for $R>0$ if for any $n$ and pairwise intersecting metric balls $B_1, \dots, B_n$, the total intersection $\displaystyle \bigcap_i \calN_R(B_i)$ is nonempty.  
\end{definition}

    Let $B_R(p)$ be a $d_{\infty}$ ball of radius $R$ around a point $p\in \calX$ and let $a, b\in B_R(p)$. Let $x\in \calX$ and $m=\mm_{\calX}(a, b, x).$ Let $F=\{p, a, b, x, m\}$. Since $\calX$ is a LQC space, there is a cubical model $(\calQ_F, \Phi_F, \Psi_F)$ for $\hull_{\calX}(F)$. For each $f\in F$, denote by $\hat{f}$ the point $\Psi_F(f)\in\calQ_F$. For $i\in \{1, 2\}$, consider the $d^{\infty}$ balls $B_i:=B_{R+iD}\big(\Psi_F(p)\big)\subset \calQ_F$, where $D$ is the median quasi-isometry constant for $\Psi_F$ and $\Phi_F$ given by Theorem \ref{thm:dp-properties}. We have that, for all $y, z\in F$, $|d_{\infty}(y, z)-d_{\calQ_F}(\hat{y}, \hat{z})|< D$. Thus $\ha, \hb \in B_1$. Let $\mm_{\calQ_F}:\calQ_F^3\rightarrow\calQ_F$ be the median map for $\calQ_F$. By \Cref{lemma:linf_implies_l1} and \Cref{lemma:l1_implies_median}, the $B_i$ are median convex, so $\mm_{\calQ_F}(\ha, \hb, \hx)\in B_1$. The distance between $\hat{m}$ and $\mm_{\calQ_F}(\ha, \hb, \hx)$ is bounded above by the constant $D$, so $\hat{m}\in B_2$.

    \smallskip
    Consider the image $\Phi_F(\calQ_F)\subset(\calX, d_{\infty})$. Since $|d_{\infty}(\Phi_F(\hat{y}), \Phi_F(\hat{z}))-d_{\calQ_F}(\hat{y}, \hat{z})|<D$ for all $y, z\in F$, we have that $\Phi_F(\hat{a})$, $\Phi_F(\hat{b})$, $\Phi_F(\mm_{\calQ_F}(\hat{a}, \hat{b}, \hat{x}))$, and $\Phi_F(\hat{m})\in B_{R+3D}(\Phi_F(\hat{p}))$. \Cref{defn:strong coarse median} gives us a constant $\kappa(5)$ such that $d_{\infty}(m, \Phi_F(\hat{m}))<\kappa(5)$, so $d_{\infty}(m, \Phi_F(\hat{p}))<R+3D+\kappa(5)$. Since $d_{\infty}(p, \Phi_F(\hat{p}))<\kappa(5)$ as well, $d_{\infty}(m, B_R(p))<3D+2\kappa(5).$ We conclude that $d_{\infty}$ balls are median quasi-convex. \qed

\section{Morse implies strong contraction}\label{sec:strongly contracting}

In this section, we prove that Morse quasi-geodesics in colorable HHSes are strongly contracting with respect to the $d_1, d_2$ and $d_{\infty}$ metrics, and in fact any quasicubical metric whose cubical analogue satisfies this property.  More generally, we show this statement for stable subsets in the the sense of \cite{DurhamTaylor:stability}:

\begin{definition} \label{defn:Morse}
A quasigeodesic $q$ in a metric space $X$ is called \textbf{\em Morse} if there exists a function  $f: [1, \infty)\times [0, \infty)\rightarrow[0, \infty)$ called the \textbf{\em Morse gauge} of $f$ so that any $(K,C)$-quasigeodesic with endpoints on $q$ stays in the $f(K,C)$-neighborhood of $q$.  A subset $Y \subset X$ is called $f$-\textbf{\em stable} if every pair of points in $Y$ is connected by an $f$-Morse quasigeodesic that lies in $Y$. 
\end{definition}

The Morse property for a subset $Y$ (studied first in detail under the guise of strong quasiconvexity by Tran \cite{tran2019strongly}) is known to be related to a variety of contracting properties of projections onto it, even in the very general setting of proper geodesic metric spaces \cite{arzhantseva2017characterizations}.  In our setting, we want to verify the strongest possible version of the contracting property. 

\begin{definition}
    Given $D>0$, we say that a subset $Y$ in a metric space $X$ is \emph{\textbf{$D$-strongly contracting}} if for any metric ball $B$ with $B \cap Y = \emptyset$, we have $\mathrm{diam} \hspace{.05in} \pi_Y(B) < D$. When $D$ is not specified, $Y$ is said to be \emph{\textbf{strongly contracting.}}
\end{definition}

Given a subset $Y \subset X$ of a metric space, let $\pi_Y: {\calX}\rightarrow 2^Y$ be the $1$-closest point projection map to $Y$, i.e. $\pi_Y(p) = \{z \in Y| \hspace{.05in} d_{\calX}(z,p) \leq d_{\calX}(Y, p) + 1\}$.

\begin{remark}
    We note that the choice of $1$ here is only for convenience.  In fact, in Lemma \ref{lem:almost cpp} below, we show that the $\epsilon$-closest point projection to contracting in a roughly geodesic space is uniformly close to the $1$-closest point projection.
\end{remark}

We next formalize a definition relating these two which has appeared elsewhere, see e.g. the statement of \cite[Theorem A]{sisto2024morse}.

\begin{definition}\label{defn:MQC}
    We say that a metric space $X$ satisfies property \textbf{\em (MQC)} (respectively, \textbf{\em (SSC)}) if Morse quasigeodesics (resp., stable subsets) are \textbf{\em strongly contracting quantitatively}.  That is, if $\gamma \subset X$ is a $N$-Morse $(K,C)$-quasigeodesic (resp., $N$-stable subset), then $\gamma$ is $D$-strongly contracting for some constant $D$ independent of $\gamma$.  We similarly define property (MSC) if Morse subsets are strongly contracting. 
\end{definition}

\begin{remark}
     In the above definition, the dependence of the constant $D$ cannot be limited to only $N,K,C$.  For instance, the contracting constant for a quasiconvex subset of a $\delta$-hyperbolic space depends on $\delta$ in addition to the quasiconvexity constant.  In our setting of LQC spaces, the contracting constant will depend on the constants associated to the various maps involved in the definition.
\end{remark}

The main goal of this section is to prove Theorem \ref{thmi:contracting}, which we can now restate using our new terminology:

\begin{thm}\label{thm:contracting, precise}
    Let $\calX$ be a locally quasicubical space and $p\in \N$ such that the $\ell^p$ metric on a CAT(0) cube complex satisfies (MQC).  Then $\calX$ satisfies the $(SSC)$ property.
\end{thm} 

\begin{remark} 
The only $p$ known to satisfying the necessary property for Theorem \ref{thm:contracting, precise} are $p\in\{1, 2, \infty\}$. The result that Morse quasigeodesics are strongly contracting for $\ell^2$-metrics on a CAT(0) cube complex is in \cite[Theorem 3.4]{sultan2014hyperbolic}.  The result for $\ell^1$ metrics on a CAT(0) cube complex is \cite[Lemma 4.6]{genevois2020hyperbolicities}. Finally, the $\ell^{\infty}$ metric on a CAT(0) cube complex is injective \cite{mai1983injective, van1998collapsible} and hence has this property by \cite[Theorem A]{sisto2024morse}).
\end{remark}

This gives further motivation for the following natural question:

\begin{question}
    For which values of $1 \leq p \leq \infty$ does the $\ell^p$ metric on a CAT(0) cube complex satisfy property (SSC) or even (MQC)?
\end{question}

\subsection{Property (MQC) for for $d_{\infty}$}

We pause briefly to observe that property (MQC) holds for the $d_\infty$ metric via work of Sisto--Zalloum \cite{sisto2024morse}:

\begin{cor}
    Let $\calX$ be an LQC space. A subset $Y\subset (\calX, d_\infty)$ is Morse if and only if it is strongly contracting.
\end{cor}

\begin{proof}
    Theorem A of \cite{sisto2024morse} states that Morse subsets of injective spaces are strongly contracting, so the injective hull of $(\calX, d_{\infty})$ satisfies (MSC).  By Corollary \ref{cor:d_inf_injective}, $(\calX, d_{\infty})$ is coarsely injective, so by Proposition \ref{prop:Morse implies contracting under qi}, $(\calX, d_{\infty})$ satisfies (MSC).
\end{proof}

\subsection{Some preliminary lemmas}

Before we begin the proof of Theorem \ref{thm:contracting, precise}, we need some short lemmas.  The first allows us to export Morseness to cubical models:

\begin{lemma}\label{lem:morse-geodesics-in-Q}
    Let $\calX$ be locally quasicubical.  Suppose that there is a Morse quasi-geodesic $q$ connecting $a,b\in \calX$. Then if $F\subset {\calX}$ is a finite set such that $a, b\in F$, then there is a Morse quasi-geodesic $\hat{g}$ connecting $\Psi_F(a)$ and $\Psi_F(b)$ in $Q_F$ of a quality depending only on the Morse gauge of $q$, $|F|$, and the LQC constants of $\calX$. 
\end{lemma}

\begin{proof}

First, observe that $q$ must be uniformly close to the median hull of $a,b$, as it is, by Morseness, uniformly close to the uniform median quasigeodesic between $a,b$ provided by Lemma \ref{lem:qg connected}, which is itself uniformly close to $\hull_{\calX}(a,b)$.  Hence the projection of $q$ to $\hull_{\calX}(a,b)$ is uniformly close to $q$ and thus Morse with a Morse gauge depending only on the Morse gauge of $q$.  Thus, by replacing $q$ with this projection, we may assume that $q \subset \hull_{\calX}(a,b)$.

Since $a,b \in F$, we have that $\hull_{\calX}(a,b) \subset \hull_{\calX}(F)$, and hence $q \subset \hull_{\calX}(F)$.  Since the model map $\Psi_F:\hull_{\calX}(F) \to \calQ_F$ is a quasi-isometry of quality depending only on $\calX$ and $|F|$, we have that $\Psi_F(q)$ is a Morse quasigeodesic of the desired quality.

\end{proof}

The second is a useful observation about changing the parameter of a coarse closest point projection.

\begin{lemma}\label{lem:almost cpp}
    Suppose that $Y$ is a $D$-contracting subset in a $C$-rough geodesic metric space $\calX$.  Then for every $\epsilon>0$ there exists $\delta = \delta(D,C,\epsilon)>0$ so that for any $p \in \calX$, the set of $\epsilon$-closest point projections to $Y$ has diameter at most $\delta$. 
\end{lemma}

    \begin{proof}
    Let $R = d_X(p, Y)$ and let $a,b$ be $\epsilon$-closest points to $p$ on $Y$.  Let $a_0 \neq a$ and $b_0 \neq b$ be points along $C$-rough geodesics from $p$ to $a,b$, respectively, so that $\epsilon+C< d_{\calX}(a,a_0) < \epsilon + 2C$ and $\epsilon+C< d_{\calX}(b,b_0) < \epsilon + 2C$. Then $a_0,b_0 \in B_{R-C}(p)$. Since this ball is disjoint from $Y$ by construction, there exist $a'_0,b'_0 \in Y$ that are $1$-closest points of $a_0,b_0$ to $Y$ with $d_{\calX}(a'_0,b'_0) < D$. On the other hand, 
    $$d_{\calX}(a_0, a'_0) \leq d_{\calX}(Y, a_0) + 1\leq d_{\calX}(a,a_0) + 1 \leq \epsilon +2C +1$$ and similarly for $b_0,b'_0$.  Hence $d_{\calX}(a_0,b_0) < D + 2\epsilon + 4C +2$, proving the lemma via the triangle inequality.
    \end{proof}

Finally, we end with a proof of a lemma which will provide a useful reduction in a few places where we want to transport the strong contracting property via a rough isometry.

\begin{lemma}\label{lem:contracting, smaller ball}
 Let $\calX$ be a $C$-roughly geodesic metric space for some $C>0$.  For every $D>0$ and $\rho>0$, there exists $D' = D'(D,\rho, C)>0$ so that the following holds.  Let $Y \subset \calX$ a subset and $\pi_Y:\calX \to Y$ the $1$-closest point projection.  Suppose that for every $\go \in \calX - Y$, we have that $\diam_{\calX}(\pi_Y(B_{R- \rho}(\go))<D$, where $R<d_{\calX}(\go, Y)$.  Then $\diam_\calX(\pi_Y(B_R(\go)))<D'$.

\end{lemma}

\begin{figure}[h]
  \begin{center}
    \includegraphics[scale=.8]{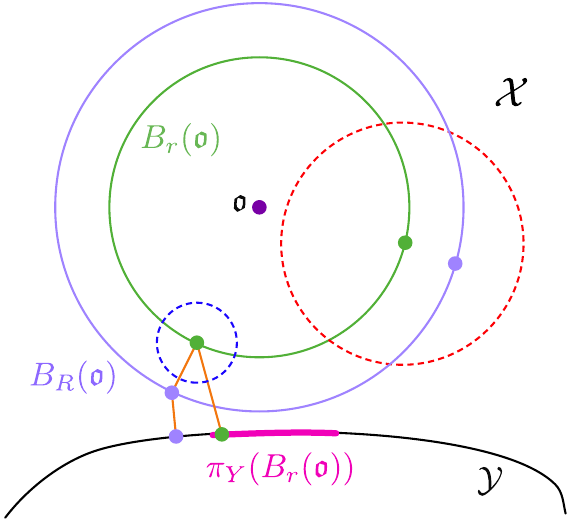}
\end{center} 
\caption{The proof of Theorem \ref{thm:contracting, precise} via Lemma \ref{lem:contracting, smaller ball}.  Every point $x \in B_R(\go) - B_{R-\rho}(\go)$ is within $\rho + C$ of some point $y \in B_{R-\rho}(\go)$.  There are two cases, depending on whether $x \in B_{d_{\calX}(y,Y) - \rho}(y)$ or not.  Lemma \ref{lem:contracting, smaller ball} reduces the argument to the first case (shown in red), and in the second case (shown in blue), $x,y$ are uniformly close to $Y$, and hence their projections are uniformly close by a triangle inequality argument (indicated by the orange segments).}

\label{fig:coarse lipschitz ball}
\end{figure}

\begin{proof}
    We need to show that $B_R(\go)$ has a projection to $Y$ whose diameter is controlled by $D,C,$ and $\rho$.  For this, let $x \in B_R(\go) - B_{R-\rho}(\go)$.  Since $X$ is a $C$-roughly geodesic space, there is some point $y \in B_{R-\rho}(\go)$ with $d_{\calX}(x,y) < \rho + C =: C''$, which we note is uniformly bounded.  Now if the ball of radius $d_{\calX}(y,Y) - \rho$ around $y$ contains $x$, then $x,y$ project uniformly close on $Y$ by assumption.   Otherwise, 
    $$d_{\calX}(y,Y) - \rho < d_{\calX}(x,y) < \rho + C,$$
    and hence $x,y$ are uniformly close to $Y$, at distance at most $K =3\rho + 2C$ depending only on $\calX$. See Figure \ref{fig:coarse lipschitz ball}.

    In this case, we can apply the triangle inequality twice to see that 
    $$d_{\calX}(\pi_Y(x), \pi_Y(y)) \leq d_{\calX}(\pi_Y(x),x) +d_{\calX}(x,y) + d_{\calX}(y,\pi_Y(y)) \leq  (K+1) + C'' + (K+1),$$
    where the $+1$ comes from the fact that $\pi_Y$ is a $1$-closest point projection.  Since the above quantity is uniformly bounded, this completes the proof of the lemma.
    
\end{proof}

\subsection{Proof of Theorem \ref{thm:contracting, precise}} \label{subsec:proof of SSC}

We now prove that the $d_p$ metric on a LQC space $\calX$ satisfies property (SSC) whenever the $\ell^p$-metric on a CAT(0) cube complex satisfies (MQC).

During the proof, for $Y \subset \calX$, we use the notation $\diam_p(Y)$ to represent the diameter of the set $Y$ in the $d_p$ metric on $\calX$, while the notation $B_r(\go)$ refers to a ball of radius $r$ around a point $\go$.

Also, a ``uniform'' quantity will refer to a quantity that only depends on the ambient LQC structure.  To simplify notation, will also use hat-notation to denote the images of points in $\calX$ in any cubical model, e.g. given a point $a \in F \subset \calX$, we set $\Psi_F(a) = \ha \in \calQ_F$. This will not become too confusing as we work with a single five-point cubical model throughout.
Let $Y\subset ({\calX}, d_p)$ be a stable subset and $\pi_Y:\calX \to Y$ the $1$-closest point projection. Let $B_R(\go)$ be a ball of radius $R$ around $\go$, where $d_p(\go, Y)> R$.  To show $Y$ is strongly contracting, it suffices to show that the diameter of the projection of $B_R(\go)$ to $Y$ is bounded above by a uniformly bounded constant.

By Lemma \ref{lem:contracting, smaller ball} (see also Figure \ref{fig:coarse lipschitz ball}), it suffices to control the diameter of the projection to $Y$ of a ball of smaller radius, $B:=B_r(\go)$, where the difference $\rho:=R-r$ is a uniformly bounded constant.  We will show that the projection of $B$ to $Y$ has uniformly bounded diameter.  The point here is that the image of (certain points in) $B$ in an appropriate cubical model will be disjoint from a certain relevant Morse geodesic. Choosing $r$ takes careful bookkeeping, because we need to pass back and forth between the cubical models, and one needs to keep track of how the (additive) errors build up.

 \begin{figure}
  \begin{center}
    \includegraphics[scale=.65]{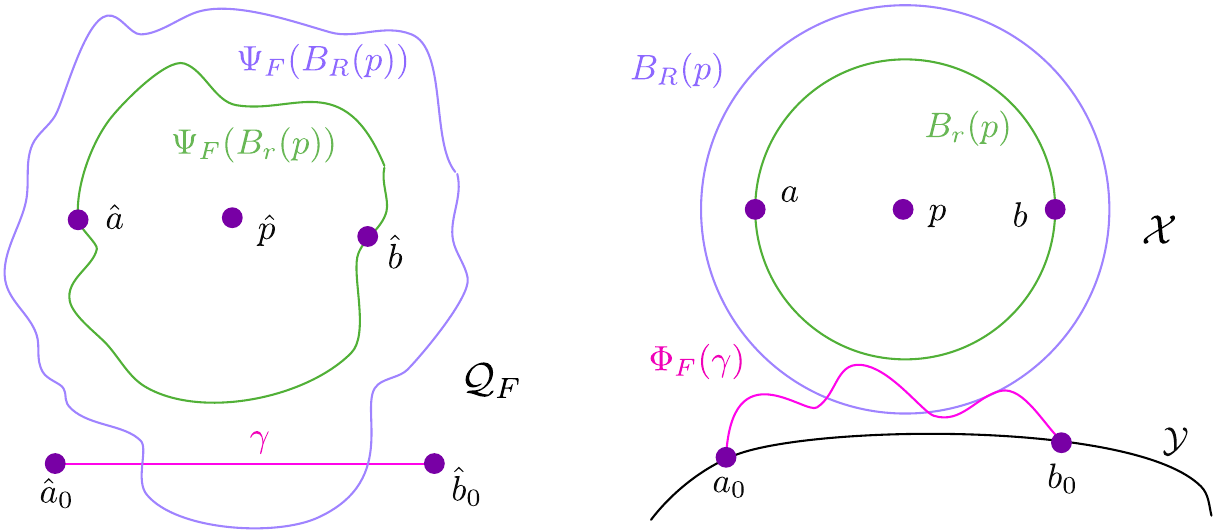}
\end{center}

\caption{A schematic for the setup of step (1) of the proof of Theorem \ref{thm:contracting, precise}.  We first consider the projection of the smaller ball $B_r(\go)$ because the proof relies on moving between the LQC space $\calX$ and a certain cubical model (via \Cref{defn:LQC}), which can change distances between points by a uniform additive constant. Taking a smaller radius ensures the images $\ha = \Phi_F(a)$ and $\hb = \Phi_F(b)$ of $a,b$ in the cubical model $\mathcal{Q}_F$ are closer to $\hgo$ than $\hgo$ is to the geodesic in $\mathcal{Q}_F$ between $\ha_0, \hb_0$.  The figure is only an illustration for intuition, and unlike what is shown,  $\Psi_F$ is only defined on the intersections of $B_r(\go)$ and $B_R(\go)$ with $\hull_{\calX}(F)$.}

\label{fig:small_ball}

\end{figure}

\smallskip

For this argument, we will use cubical models for sets of points of cardinality at most 5.  For such a set $F$, the maps $\Psi_F:\hull_{\calX}(F) \to \calQ_F$ and $\Phi_F:\calQ_F \to \hull_{\calX}(F)$ are $(1,
C)$-quasiisometries with respect to their respective $\ell^p$-metrics with $C$ as in Theorem \ref{thm:dp-properties}.  Also, using stability of $Y$, let $C'=C'(Y, \calX)>0$ denote the diameter of the neighborhood of $Y$ in which any $(1,3C)$-quasigeodesic with endpoints on $Y$ must stay.  See Figure \ref{fig:small_ball}.

We will define a radius $r$ so that $\rho=R - r$ is bounded, as follows.  Let $a,b \in B_r(\go)$ be points realizing the diameter of $\pi_Y(B_r(\go))$ with $a_0 \in \pi_Y(a)$ and $b_0 \in \pi_Y(b)$ realizing that diameter, i.e. $d_p(a_0,b_0) = \diam_p\big(\pi_Y(B_r(\go)\big)$.  Let $F=  \{a,b,\go,a_0,b_0\}$ and consider the cubical model $(\calQ_F, \Phi_F, \Psi_F)$ for $\hull_{\calX}(F)$ provided by Definition \ref{defn:LQC}.  Using hat notation as above, e.g. $\ha_0=\Psi_F(a_0)$, we note that it suffices to uniformly bound $d^p_{\calQ_F}(\ha_0,\hb_0)$, since this quantity is uniformly close to $d_p(a_0,b_0)$ by item (3) of Theorem \ref{thm:dp-properties}. 

We see that $d^p_{\calQ_F}(\ha,\hgo)< r+C$ and $d^p_{\calQ_F}(\hb,\hgo)< r+C$.  On the other hand, if $\gamma$ is the $d^p$-geodesic in $\calQ_F$ between $\ha_0,\hb_0$, then $\Phi_F(\gamma)$ is a $(1,C)$-quasigeodesic in $\calX$ which can be extended by item (3) of Theorem \ref{thm:dp-properties} to a $(1, 3C)$ quasi-geodesic between $a_0$ and $b_0$, so $d_p\big(\Phi_F(\gamma), \go\big)>R-C'$. Hence $d^p_{\calQ_F}(\gamma, \hgo) > R - C' - C$.  Hence if we choose $r = R - 3C - C'$, we can guarantee that $d^p_{\calQ_F}(\ha, \hgo) < d^p_{\calQ_F}(\hgo, \gamma)$ and $d^p_{\calQ_F}(\hb, \hgo) < d^p_{\calQ_F}(\hgo, \gamma)$, and thus that $\ha,\hb$ lie in an $d^p$-metric ball $\hat{B}$ around $\hgo$ that is disjoint from $\gamma$. 

Note that $\gamma$ is Morse by Lemma \ref{lem:morse-geodesics-in-Q}. By assumption, $\gamma$ is strongly contracting. Thus there is a uniform bound $A$ on the diameter of the closest point projection of $\hat{B}$ to $\gamma$, depending only on the Morse gauge of $\gamma$. Let $a_1, b_1$ be the closest point projections of $\ha, \hb$, respectively, to $\gamma$. By the statement above, $\diam^p_{\calQ_F}\left(\{a_1\}\cup\{b_1\}\right)\leq A$.

    \medskip

Recall that since $a_0 \in \pi_Y(a)$, we have by definition that $d_p(a, a_0) \leq d_p(a, Y) + 1$.  Additionally, $\Phi_F(a_1)$ lies on the extension of the uniform quasi-geodesic $\Phi_F(\gamma)$ which has endpoints $a_0, b_0$ and hence lies uniformly close to $Y$ by stability.  Note that
    $$d^p_{\calQ_F}(\ha, a_1) \overset{+}{\asymp} d_p(\Phi_F(\ha), \Phi_F(a_1)) \overset{+}{\asymp} d_p(a, \Phi_F(a_1))$$ 
    and in particular that $|d^p_{\calQ_F}(\ha, a_1) - d_p(a, \Phi_F(a_1))| < 3C$. For similar reasons, $|d^p_{\calQ_F}(\ha, \ha_0) - d_p(a, a_0)| < C$.

    We have $d_p(a, Y)\leq d_p(a, \Phi_F(a_1))+C'$.  This follows from the triangle inequality using a 1-closest point projection $w$ of $\Phi_F(a_1)$ to $Y$: the distance from $a$ to $w$ is at least the distance from $a$ to $Y$, and the distance from $w$ to $\Phi_F(a_1)$ is at most $C'$.  Thus using item (3) of Theorem \ref{thm:dp-properties}, we get that
    $$d_{\calQ_F}^p(\ha, \ha_0) - C \leq d_p(a,a_0) \leq d_p(a, Y) + 1 \leq d_{\calQ_F}^p(\ha, a_1) + C + C' + 1.$$
    On the other hand, $d^p_{\calQ_F}(\ha,a_1) \leq d^p_{\calQ_F}(\ha,\gamma) +1$.  Hence
    $$d^p_{\calQ_F}(\ha,a_0) \leq d^p_{\calQ_F}(\ha,\gamma) + 2C +C' + 2.$$
    This implies that $\ha_0$ is a $(2C+ C'+2)$-closest point projection to $\gamma$, and hence is uniformly close to $a_1$ by Lemma \ref{lem:almost cpp}.  The argument for $b_1$ being uniformly close to $\hb_0$ is similar.  Since $d_p(\Phi_F(a_1), \Phi_F(b_1))\leq A+1$ for $A$ uniform, it follows that $d_p(a_0,b_0)$ is uniformly bounded, as required. \qedhere

  \subsection{Applications to acylindrical hyperbolicity and Morse local-to-global}

We now observe some quick applications of Theorem \ref{thm:contracting, precise}, namely Corollary \ref{cori:Morse ltg}.  We recall the relevant definitions now.
\smallskip

We begin with our discussion of acylindrical hyperbolicity.

\begin{definition}\label{defn: acylindrical, acylindrically hyperbolic}
    An isometric action of a group $G$ on a metric space $X$ is called \emph{\textbf{acylindrical}} if for every $\epsilon>0$ there exist $R, N>0$ such that for each two points $x, y\in X$ with $d_X(x, y)\geq R$, there are at most $N$ elements of $G$ satisfying $$d_X(x, gx)\leq \epsilon\text{ and }d_X(y, gy)\leq \epsilon.$$ A group $G$ is called \emph{\textbf{acylindrically hyperbolic}} if there is a generating set $S$ for $G$ such that $\Cay(G; S)$ is hyperbolic, non-elementary, and the action of $G$ on $\Cay(G; S)$ is acylindrical.
\end{definition}

\begin{definition}
    Let $G$ be a group acting on a metric space $(X, d)$. A loxodromic element $g\in G$ is \emph{\textbf{weakly proper discontinuous}}, or \emph{\textbf{WPD}}, if for any $x\in X$ and $\epsilon\geq 0$, the set $$\{h\in G\mid d(x, hx)\leq \epsilon \text{ and }d(g^Nx, hg^Nx\leq \epsilon\}$$
    is finite.
\end{definition}

The following is the first half of Corollary \ref{cori:Morse ltg}:

\begin{cor}
    Let $p\in\{1, 2, \infty\}$. Consider a finitely generated group $G$ acting geometrically on a $G$-LQC structure $(\calX, d_p)$, and assume $G$ is not virtually cyclic. Then $G$ is acylindrically hyperbolic if $G$ contains a Morse ray.
\end{cor}

\begin{proof}
    We closely follow the proof of Corollary 4.8 of \cite{sisto2024morse}. Since $(X, d_p)$ has the Morse local-to-global property by (b) above, so does $G$. By Proposition 4.8 of \cite{russell2022local}, $G$ contains a Morse element. Since the action is proper, it is acylindrical, so the Morse element is WPD.  By Theorem H of \cite{BBF}, $G$ acts on a hyperbolic space with a loxodromic WPD, so $G$ is acylindrically hyperbolic as it is not virtually cyclic.
\end{proof}

\smallskip

We now move onto recalling the definition of Morse local-to-global.

\begin{definition} \label{defn:Morse ltg}
    Let $X$ be a metric space, $L>0$, $k\geq 1$, $C\geq 0$, and $f$ be a Morse gauge.  A map $\gamma: [a, b]\rightarrow X$ is an \emph{$(L; f; k, C)$-\textbf{local} Morse quasigeodesic} if for any $s\leq t$ such that $s, t\in [a, b]$ with $|s-t|\leq L$ we have that the restriction of $\gamma$ to $[s, t]$ is an $f$-Morse $(k, C)$-quasigeodesic.

    A metric space $X$ satisfies the \emph{\textbf{Morse local-to-global property}} if any $(L; f; k, C)$-local Morse quasigeodesic is an $f'$-Morse (global) $(k', C')$-quasigeodesic for some $f', k', C'$ depending only on $f, k,$ and $C$.
\end{definition}

The following corollary is the second half of Corollary \ref{cori:Morse ltg}:

\begin{cor}
    Let $(\calX, d_p)$ be an LQC space where $p\in\{1, 2, \infty\}$. The metric space $(X, d_p)$ satisfies the Morse local-to-global property.
\end{cor}

\begin{proof}
    Given the proof of Theorem \ref{thm:contracting, precise}, the result follows directly from Proposition 4.7 of \cite{sisto2024morse}.
\end{proof}

\section{Web graphs: Graphical models for roughly geodesic spaces}\label{sec:graph models}

The quasi-cubical metrics provided by the LQC property are proper metric spaces which are usually only roughly geodesic spaces.  Since many of the applications of our main results require working with geodesic spaces, in this section, we provide a new construction we call a \emph{web graph} which ``straightens'' such a roughly geodesic space into a geodesic space.  The benefit here is that we get a rough isometric embedding of any roughly geodesic space into a geodesic space (with coarsely dense image), but with the downside that the geodesic space is a locally infinite weighted graph and hence not proper, even if the original space was proper.

\smallskip
After some basic definitions around discrete rough geodesics, we begin by describing the basic construction underlying web graphs and then give several variations, including the discrete version producing countable weighted graphs from Theorems \ref{thmi:web graph, detailed} and \ref{thmi:web graph no group} as well as the wilder 1-complex from Theorem \ref{thmi:web graph main}.

\subsection{Basics of rough geodesics}

Our web graph construction requires working with discrete rough geodesics.  We will explain shortly how this is always possible.

\smallskip

We begin with the definition of a discrete rough geodesic:

\begin{definition}\label{defn:discrete rough geodesic}
    Let $\calX$ be a metric space.  A \textbf{\em discrete $C$-rough geodesic} between $x$ and $y$ is a sequence of points $x=x_0$, $x_1, x_2, \ldots, x_{n_{x,y}}=y$ satisfying the following: for any $0\leq i<j \leq n_{x,y}$, we have $$\left|d_{\calX}(x_i, x_j)-|i-j|\right|\leq C.$$
\end{definition}

The following elementary observation allows us to assume that we are always working with a collection of discrete rough geodesics:

\begin{lemma}\label{lem:discretize rough geodesics}
    If $g_{a,b}:[0,d] \to \calX$ is a $C$-rough geodesic between $a,b \in \calX$, then there exists a discrete $C$-rough geodesic $g'_{a,b}:\{0, \dots, d'\} \to \calX$ with $g'_{a,b} \subset g_{a,b}$ and where $d' = d$ if $d \in \mathbb Z$ and $d' = \lfloor d \rfloor + 1$ otherwise.

\end{lemma}

\begin{proof}
    Simply define $g'_{a,b}$ at the integer points of $[0,d]$, and if $d \notin \mathbb Z$ so that $d' = \lfloor d \rfloor + 1$, then set $g'_{a,b}(d') = g_{a,b}(d)$.  Checking the $C$-rough geodesic property is straightforward, so we leave it to the reader.
\end{proof}

\begin{remark}\label{rem:discrete and continuous}
Discrete quasigeodesics are naturally defined by discrete parameter intervals, i.e. intervals in $\mathbb Z_{\geq 0}$.  Any such discrete quasigeodesic $\gamma$ can be converted into a quasigeodesic $\widehat{\gamma}$ of the same quality whose parameter set is an interval as follows: if $\gamma:\{0,\dots, n\} \to \calX$, then $\widehat{\gamma}:[0,n]\to \calX$ with $\widehat{\gamma}(t) = \gamma(\lfloor t\rfloor)$.
\end{remark}

The next lemma follows directly from Definition \ref{defn:discrete rough geodesic}:

\begin{lemma}\label{lem:basics of rough geodesics}
    For any $C>0$, every discrete $C$-rough geodesic between $x,y \in \calX$ satisfies $|n_{x,y}-d_{\calX}(x,y)|\leq C$ and hence that
    $$1-\frac{C}{{n_{x,y}}} \leq \frac{d_{\calX}(x, y)}{n_{x,y}} \leq 1+\frac{C}{n_{x,y}}.$$
\end{lemma} 

The following lemma is useful in the proof of Lemma \ref{lem:rough to sparse} below:

\begin{lemma}\label{lem:small gap} 
    If $\gamma$ is a $C$-rough geodesic between $a,b \in  \calX$ with $d_{\calX}(a,b)\geq 4C$, then there exists $p \in \gamma$ so that $C\leq d_{\calX}(p, b)\leq 6C+2$.
\end{lemma}

\begin{proof}
    Without loss of generality, we may assume that $C \geq 1$.  Let $\gamma:[0, d_{\calX}(a,b)]\to \calX$ be a $C$-rough geodesic and set $k = \lfloor d_{\calX}(a,b)\rfloor $, so that $d_{\calX}(\gamma(k), b)\leq C + |k - d_{\calX}(a,b)| \leq C + 1$.
    
    Let $1 \leq i\leq k$ such that $4C \leq k-i \leq 4C+1$.  Then the fact that
    $$|d_{\calX}(\gamma(i), \gamma(k)) - (k-i)|<C$$
    implies that
   $$ -C + 4C \leq d_{\calX}(\gamma(i), \gamma(k)) \leq C+ (4C+1)$$
   and hence that
   $$3C \leq d_{\calX}(\gamma(i), \gamma(k)) \leq 5C+1.$$
   On the other hand, since $d_{\calX}(\gamma(k), b) < C+1$, it follows that
   $$C\leq 2C-1 \leq d_{\calX}(\gamma(i), b) \leq 6C+2.$$
This completes the proof.
   
\end{proof}

Finally, we need the following basic lemma:

\begin{lemma}\label{lem:transfer rough geodesic}
    Let $C>0$. Suppose that $\phi:\calX \to \calY$ is a $C$-rough isometry with $C$-coarsely dense image and that $\calX$ is $C$-roughly geodesic.  Then $\calY$ is $3C$-roughly geodesic.
\end{lemma}

\begin{proof}
    Let $a_0,b_0 \in \calY$ and let $a = \phi(x)$ and $b = \phi(y)$ with $d_{\calY}(a,a_0)<C$ and $d_{\calY}(b,b_0)<C$.  If $\gamma$ is a $C$-rough geodesic between $x,y$, then $\phi(\gamma)$ is a $2C$-rough geodesic between $a,b$ (see e.g. \cite[Exercise I.8.16(2)]{bridson-haefliger}).  Extending this image to $a_0$ and $b_0$ increases the additive error on the quasi-geodesic by at most $C$, completing the proof.
\end{proof}

\subsection{Web graphs and their geodesics}

The basic construction of a web graph is quite general.  Given any space $\calX$ with a transitive family $\calP$ of $C$-rough geodesics for fixed $C>0$, one instantiates a geodesic between each pair of points in $\calX$ and each rough geodesic between them in $\calP$ and then pins the geodesic to that rough geodesic.  As we shall see, requiring different properties of $\calP$ (e.g., invariance under a group action) produces different geodesic completions with different properties (e.g., equivariance).

For this discussion, we fix $\calX$ to be a discrete, $C$-roughly geodesic space.  We also assume that all rough geodesics between points in $\calX$ are discrete using Lemma \ref{lem:discretize rough geodesics}.

The following defines a weighted graph $\hX$ over $\calX$.  The definition depends on a choice of a \emph{transitive family} $\calP$ of rough geodesics for $\calX$, i.e. a choice of rough geodesic $g_{a,b}$ connecting each pair of points $a,b \in \calX$.

\begin{definition}[The web graph over $\calX$]\label{defn:web graph}
    Given a discrete $C$-roughly geodesic space $(\calX,d_{\calX})$ and a transitive family $\calP$ of discrete $C$-rough geodesics, we can construct a $1$-complex $\hX$ containing $\calX$ via the following procedure: 
\begin{enumerate}
    \item The vertices of $\hX$ contain the points of $\calX$.
    \item For each unordered pair of points $\{a, b\}\subset \calX$, there is an edge $\gamma_{a,b}$ in $\calX$ of length $d_{\calX}(a,b)$ with endpoints $a$ and $b$.  We call these edges \textbf{$\gamma$-edges}.
    \item We then add a second layer of \textbf{\em pinning vertices} to each $\gamma_{a,b}$ as follows.  For each discrete $C$-rough geodesic $g_{a, b}$ in $\calP$ between $a$ and $b$, let $n_{a,b} + 1$ be the number of points in $g_{a,b}$. Denote the $i^{th}$ point along $g_{a,b}$ by $g_{a,b}(i),$ beginning with $g_{a,b}(0)=x$.  Subdivide $\gamma_{a,b}$ into $n_{a,b}$ subintervals of length $\frac{d_{\calX}(a,b)}{n_{a,b}}$, placing a new vertex in $\hX$ at each subdivision point.
    \item Finally, for each $a,b \in \calX$ and each $1 \leq i \leq n_{a,b}-1$, connect the $i^{th}$ vertex along $\gamma_{a,b}$ to $g_{a,b}(i)$ via an edge of length $3C$.  We call these edges \textbf{pinning edges}.
\end{enumerate}
\end{definition}

Clearly $\hX$ is path connected, as every point not in $\calX$ is connected to a point in $\calX$ by a path, and the $\gamma$-edges connect all points in $\calX$.  We endow $\hX$ with its induced path metric.

Note that if we only take the points of $\calX$ and attach the $\gamma$-edges (and not pinning vertices and edges), then the resulting space is a geodesic metric space into which $\calX$ admits an isometric embedding, but the image is far from coarsely dense.  The pinning edges and vertices are there to pin down these new edges to existing almost-geodesics from $\calX$, thereby connecting them to the local geometry of $\calX$.  As we shall see shortly, making the pinning edges bounded length but long enough (here, $3C$) means that the $\gamma$-edges are geodesics (Lemma \ref{lem:geodesics in hX}).

Our next goal is Proposition \ref{prop:web graphs are geodesic} below, which says that $\hX$ is a geodesic space with respect to its induced path metric.  This is not immediate since $\hX$ is not locally finite and edge lengths may be arbitrarily small unless we assume $\hX$ is discrete as we do below in Proposition \ref{prop:web graph, body}. 

The proof is in two steps.  First, the next lemma identifies $\gamma$-edges as the unique geodesics between points in the base space $\calX$.  Then we show that every reasonably efficient path between a pair of points must lie in some finite subgraph, implying that $\hX$ is a geodesic space.

\begin{lemma}\label{lem:geodesics in hX}
    For any $a,b \in \calX$, the $\gamma$-edge $\gamma_{a,b}$ is the unique geodesic between $a,b$ in $\hX$.
\end{lemma}

\begin{proof}

   Let $a,b \in \calX$.  Observe that any path from $a$ to $b$ has to pass along $\gamma$-edges and pinning edges.  We will show that any path that crosses a pinning edge can be replaced by a shorter path which crosses only $\gamma$-edges.  Since any path that passes only along $\gamma$-edges necessarily has length at least $d_{\calX}(a,b) = l(\gamma_{a,b})$ by the triangle inequality for $d_{\calX}$, the lemma will follow.

    Suppose then that $q_{a,b}$ is a path in $\hX$ between $a,b\in\calX$ containing a pinning edge.  Up to making $q_{a,b}$ shorter, we may assume it is an edge path without backtracking.  Since each pinning edge has a point of $\calX$ as one of its endpoints, every time $q_{a,b}$ crosses a pinning edge, that pinning edge is contained in a subpath $q'$ of $q_{a,b}$ of one of the following three types:
    \begin{enumerate}
        \item[(a)] There exist $v, w, c \in \calX$ and $q'$ is a path between $v,c$ which starts at $v$, proceeds out $\gamma_{v,w}$, and then crosses a pinning edge $e_1$ to $c$;
        \item[(b)] There exist $v, w, d \in \calX$ and $q'$ is a path from $d$ to $w$ which starts at $d$, crosses a pinning edge $e_2$ to $\gamma_{v,w}$, and then proceeds along that edge to $w$;
        \item[(c)] There exist $v,w,c,d \in \calX$ and $q'$ is a path from $c$ to $d$, passing first through a pinning edge $e_1$, then travels across $\gamma_{v,w}$ before exiting through a second pinning edge $e_2$ ending at $d$.
    \end{enumerate}

   The following claim says that each time $q_{a,b}$ crosses a pinning edge, we can replace the subpath of $q_{a,b}$ containing that pinning edge with a shorter path that passes across a $\gamma$-edge instead.  Hence, up to making $q_{a,b}$ shorter, we may replace it with a concatenation of $\gamma$-edges.  So it remains to prove the claim.

    \begin{clm}\label{claim:geodesic proof}
        The following hold:
        \begin{enumerate}
            \item In case (a), $\gamma_{v,c}$ is shorter than $q'$.
            \item In case (b), $\gamma_{v,d}$ is shorter than $q'$.
            \item In case (c), $\gamma_{c,d}$ is shorter than $q'$.
        \end{enumerate}
    \end{clm}

    \begin{proof}[Proof of Claim \ref{claim:geodesic proof}]

    In case (a), we claim that $\gamma_{v,c}$ is shorter than $q'$.  The length of $q'$ is 
    $$l(q') = k \cdot \frac{d_{\calX}(v,w)}{n_{v,w}} + 3C,$$
    where $n_{v,w}$ is the number of steps in the $C$-rough geodesic $g_{v,w}$, and $k$ is the number of subsegments of $\gamma_{v,w}$ from $v$ to the pinning vertex which is the endpoint of $e_1$ along $\gamma_{v,w}$.  By Lemma \ref{lem:basics of rough geodesics} and the fact that $\displaystyle \frac{k}{n_{v,w}}\leq 1$, we have that
    $$l(q') \geq k \cdot (1-\frac{C}{n_{v,w}}) + 3C \geq k + 2C.$$
    On the other hand, because $v,c$ are vertices along the $C$-rough geodesic $g_{v,w}$ between $v,w$, the length of $\gamma_{v,c}$ satisfies
    $$l(\gamma_{v,c}) = d_{\calX}(v,c) \leq k+C < l(q').$$

\medskip

    In case (b), an identical argument shows that $\gamma_{v,d}$ is shorter than $q'$.

\medskip

    For case (c), we similarly claim that $\gamma_{c,d}$ is shorter than $q'$.  The point is again that $c,d$ are vertices along the almost-geodesic $g_{v,w}$.  If there are $k$ steps along $g_{v,w}$ between $c,d$, then the reader can confirm that $l(q') \geq k + 5C$, while $l(\gamma_{c,d}) \leq k + C$.  This completes the proof of the claim and hence the lemma.
    
   \end{proof}

\end{proof}

We observe an immediate corollary:

\begin{prop}\label{prop:calX to hX}
    The inclusion map $\calX \to \hX$ is an isometric embedding with image uniformly coarsely dense as a function of $C$.
\end{prop}

The other main application of Lemma \ref{lem:geodesics in hX} is geodesicity of $\hX$:

\begin{prop}\label{prop:web graphs are geodesic}
    If $\calX$ is a $C$-roughly geodesic space, then any web graph $\hX$ over $\calX$ is a geodesic space with respect to its path metric.
\end{prop}

\begin{proof}
Let $a, b \in \hX$. Define a finite subgraph $\Gamma_a \subset \hX$ as follows.  If $a \in \calX$, then $\Gamma_a = \{a\}$.  Otherwise, there exists $x,y \in \calX$ so that either $a$ is on $\gamma_{x,y}$ or $a$ lies on a pinning edge off of $\gamma_{x,y}$.  In this case, define $\Gamma_a$ to be the finite subgraph of $\hX$ consisting of $\gamma_{x,y}$ and all pinning edges (including their endpoints) pinned to $\gamma_{x,y}$.  Define $\Gamma_b$ similarly.

Now consider $d_{\hX}(a,b) = \inf \{l(\sigma)|\sigma \textrm{ is a path between $a,b$}\}.$  By Lemma \ref{lem:geodesics in hX}, any path $\sigma$ between $a,b$ has to intersect both $\Gamma_a$ and $\Gamma_b$.  Hence, if $\sigma$ leaves $\Gamma_a$, then $\sigma$ can be replaced by a path of equal or lesser length which crosses the $\gamma$-edge between the exit vertex of $\sigma$ out of $\Gamma_a$ and the entrance vertex of $\sigma$ into $\Gamma_b$, both of which are vertices of $\calX$.  This says that we can take the infimum in the distance computation to be over paths in the finite subgraph $\Gamma_{a,b}$ that is the union of $\Gamma_a, \Gamma_b$, and all of the $\gamma$-edges between vertices from $\calX$ that are the extremal points of $\Gamma_a$ and $\Gamma_b$.

Since this is a finite graph, the infimum above must be realized by a path, which therefore a geodesic in $\hX$.  This completes the proof.

\end{proof}

\begin{figure}[h]
  \begin{center}
    \includegraphics[scale=.65]{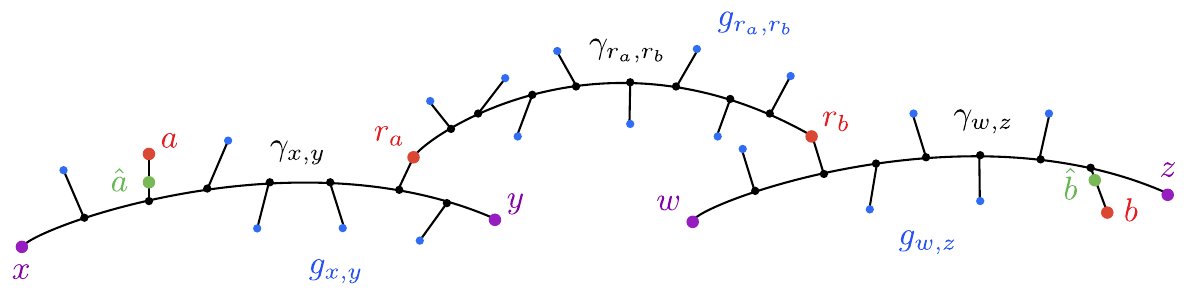}
\end{center}
\caption{An example of the most complicated form of geodesic in $\hX$, which passes through two points of $\calX$ and intersects three $\gamma$-edges and four pinning edges.  The above diagram is the relevant subtree for the points $\ha,\hb \in \hX$, with the geodesic between $\ha,\hb$ in $\hX$ being the unique edge path between them in this tree.  This path passes through the points $r_a,r_b \in \calX$, and $a,b \in \calX$ are uniformly close to $\ha,\hb$.  The $C$-rough geodesics which shadow $\sigma_{\ha,\hb}$, namely $g_{x,y}|_{[a,r_a]},g_{r_a,r_b},$ and $g_{w,z}|_{[r_b,b]}$, are indicated by the red and blue dots.}

\label{fig:general geodesic}
\end{figure}

Since geodesics in $\hX$ exist by the above proposition, Lemma \ref{lem:geodesics in hX} provides a description of all geodesics in $\hX$, which we record in the following lemma. See Figure \ref{fig:general geodesic} for an illustration of the most complicated case.

\begin{lemma}\label{lem:description of geodesics}
    Every geodesic in $\hX$ is contained in the union of at most three $\gamma$-edges and four pinning edges.
\end{lemma}
\begin{proof}
    Observe that if a geodesic in $\hX$ does not cross through a point of $\calX$, then it must be contained in (at most) the union of a $\gamma$-edge and two pinning edges attached to it.  If it crosses only one point of $\calX$, then it must be contained in (at most) the union of two $\gamma$-edges and at most three pinning edges attached to them.   Otherwise, it passes through two points of $\calX$ and hence by Lemma \ref{lem:geodesics in hX} the subpath between the two points of $\calX$ must coincide with a $\gamma$-edge between those two points.  This completes the proof as a geodesic path crossing through two points of $\calX$ is a union of a $\gamma$-edge with two (possibly empty) paths that cross no points of $\calX$.
\end{proof}

\subsection{Equivariance and brambles}

In this subsection, we make a basic observation that isometries of $\calX$ that preserve the family $\calP$ of rough geodesics act by automorphisms on $\hX$.  We then use this to give the most general version of the construction in Definition \ref{defn:web graph}.

\begin{lemma} \label{lem:individual equivariance}
    Let $\calX$ be a $C$-roughly geodesic space and $\calP$ a transitive family of $C$-rough geodesics.  If $f  \in \Isom(\calX)$ preserves $\calP$, then $\langle f\rangle$ acts by automorphisms on $\hX$ and the natural inclusion map $\phi:\calX \to \hX$ is an $\langle f\rangle $-equivariant isometric embedding with uniformly coarsely dense image (in terms of $C$). 
\end{lemma}

\begin{proof}
    Following Proposition \ref{prop:calX to hX}, it suffices to establish the equivariance statements.
    
    First, $f$ preserves the collection of discrete rough geodesics between pairs of points of $\calX$.  So for each $\gamma$-edge $\gamma_{a,b}$ in $\hX$ for $a,b \in \calX$ coming from a rough geodesic $g_{a,b}$, and for each isometry $f \in \Isom(\calX)$ of $\calX$, we have $f(g_{a,b}) = g_{f(a),f(b)}$ and so we can set $f \cdot \gamma_{a,b} = \gamma_{f(a),f(b)}$.
    
    Moreover, for each discrete rough geodesic $g_{a,b}$, the subdivision of $\gamma_{a,b}$ into subintervals of length $\frac{d_{\calX}(a,b)}{n_{a,b}}$ (here $n_{a,b}$ is the number of steps in $g_{a,b}$) will be exactly the same as the subdivision of $\gamma_{f(a),f(b)}$ corresponding to $g_{f(a),f(b)}$.  Hence $f$ also sends pinning vertices on each $\gamma_{a,b}$ to corresponding pinning vertices on $\gamma_{f(a),f(b)}$, and thus induces a map  on all of $\hX$ sending pinning edges to pinning edges.  Hence $f$ acts by automorphisms on $\hX$.

    Finally, the map $\phi:\calX \to \hX$ is clearly $f$-equivariant, completing the proof.
\end{proof}

With this equivariance statement in hand, we can now describe the most general version of our construction which possesses complete equivariance.  The idea is make $\calP$ the collection of all rough geodesics between each pair of point in $\calX$.  This adaptation was suggested to us by Harry Petyt as a way to generalize the discrete version of the web graph construction in a previous version of this article.  We develop this less wild version in the following subsections.

The following is a more detailed version of Theorem \ref{thmi:web graph main}.  Its proof follows immediately from Proposition \ref{prop:calX to hX} and Lemma \ref{lem:individual equivariance}.

\begin{thm}\label{thm:Harry's bramble}
    Let $\calX$ be a $C$-roughly geodesic space and $\calP$ the collection of all discrete $C$-rough geodesics between all points in $\calX$.  Then $\Isom(\calX)$ acts on $\hX$ by automorphisms and the natural inclusion map $\phi:\calX \to \hX$ is an $\Isom(\calX)$-equivariant isometric embedding with uniformly coarsely dense image (in terms of $C$). 
\end{thm}

While technically a graph, this object is a wild $1$-complex that we call a \textbf{\em bramble}, because, even in the case of $\mathbb R^2$, it is extremely bushy with arbitrarily short edges, and branches in uncountably many directions at every vertex. 

We will spend the rest of the section proving discretizing statements which produce much tamer graphical models at the expense of less complete equivariance.

\subsection{Discrete models for roughly geodesic spaces}\label{subsec:discrete models}

In this subsection, we give a general construction for taking a proper, roughly geodesic metric space $\calX$ and producing a countable, locally finite, coarsely dense subset $\calM \subset \calX$ so that, with respect to the induced metric from $\calX$, the inclusion map $\calM \to \calX$ is a rough isometry and $\calM$ is roughly geodesic.  The motivating case is when $\calX$ admits a geometric action by a finitely generated group $G$, where we can just take an orbit of $G$.  In Lemma \ref{lem:equivariance for hX} below, we explain how to pick a $G$-equivariant transitive family of discrete rough geodesics for the space $\calM$.

\smallskip
Besides the rough geodesic property, we need to concern ourselves with certain discreteness properties, which require some definitions.  The definitions here are standard, even if the terminology is not.

\begin{definition}[Uniformly discrete spaces]\label{defn:uniformly discrete spaces}
    We say that a metric space $\calX$ is \textbf{\em uniformly discrete} or \textbf{\em $D$-discrete} if every pair of points $a,b \in \calX$ satisfies $d_{\calX}(a,b) \geq D$.
\end{definition}

To produce uniformly discrete spaces, we need also need the notion of a net.

\begin{definition}\label{defn:nets}
    Given constants $D_1,D_2>0$, a subset $\calY \subset \calX$ of a metric space is a $(D_1,D_2)$-\textbf{\em net} if it is $D_2$-coarsely dense in $\calX$ and if $a,b \in \calY$, then $d_{\calX}(a,b)\geq D_1$.
\end{definition}

Note that nets with this definition are always countable when $\calX$ proper.  Similarly, uniformly discrete spaces are always proper metric spaces.

\begin{lemma}\label{lem:rough to sparse}
    For every $C>0$, there exists a constant $D=D(C)>0$ so that the following holds.  Let $\calX$ be a proper $C$-roughly geodesic space.  Then $\calX$ contains a $(C,9C)$-net $\calY$.  Moreover, with the induced metric, $\calY$ is a $D$-roughly geodesic $C$-discrete metric space.
\end{lemma} 

\begin{proof}
    Without loss of generality, we may assume that $C \geq 1$.  We build a $D$-net $\calY \subset \calX$ inductively as a union $\calY = \bigcup
    _n \calY_n$ as follows.

    Fix a basepoint $\go \in \calX$.  Set $\calY_0 = \{\go\}$.  For each natural number $n\geq 1$, let $\calA_n = \{x \in \calX| nC \leq d_{\calX}(\go, x) \leq (n+1)C\}$ denote the closed $nC$ annulus about $\go$.  Note that $\calA_n$ is compact for each $n$ since $\calX$ is proper and $\calA_n = \overline{B}_{(n+1)C}(\go) - B_{nC}(\go)$.

    First, observe that $\overline{B}_{3C}(\go)$ is contained in $B_{4C}(\go)$.  Now if $n \geq 3$, $p \in \calA_n$, and $\gamma$ is a discrete $C$-rough geodesic from $\go$ to $p$, then there is some point $x_p \in \gamma$ so that $C \leq d_{\calX}(x_p, p) \leq 6C+2$ by Lemma \ref{lem:small gap}.  Since the collection of $8C$ balls around $x_p$ for $p\in \calA_n$ covers $\calA_n$, there exists some finite subcollection of these balls, whose set of centers we denote by $\calY_n$, so that the $8C$-balls around the points in $\calY_n$ still cover $\calA_n$.  Moreover, note that the union of the $8C$-balls around the finitely-many points in $\calY_3$ cover $B_{3C}(\go)$, so we can take $\calY_1$ and $\calY_2$ to be empty. 

    Set $\calY = \bigcup_n \calY_n$.  If there are points $p,q \in \calY$ so that $d_{\calX}(p,q)<C$, then we can remove one of them, say $q$, and $B_{8C}(q) \subset B_{9C}(p)$.  So after removing points that are redundant in this way (which can be done inductively in each annulus), we have that $\calY$ is a $(C,9C)$-net in $\calX$.

The ``moreover'' part of the statement follows immediately from Lemma \ref{lem:transfer rough geodesic}.  This completes the proof.

\end{proof}

We next make the following basic observations when there's a group action:

\begin{lemma}\label{lem:group to almost}
    Suppose $\calX$ is a $C$-roughly geodesic space and $G$ is a finitely generated group acting properly on $\calX$.  The following hold:
    \begin{enumerate}
         \item If $\calX$ is proper and $\calM \subset \calX$ is a $(C,9C)$-net, then $G \cdot \calM \subset \calX$ with the metric induced from $\calX$ is a countable $3C$-roughly geodesic space on which $G$ acts properly by isometries. 
        \item If $G$ also acts coboundedly with $\go \in \calX$ and $G \cdot \go \subset \calX$ being $D$-coarsely dense, then $G \cdot \go \subset \calX$ is a $(D_1,D_1)$-net for $D_1 = D_1(C,D)>0$.  Moreover, with respect to the metric induced by the metric on $\calX$, the set $G \cdot \go$ is a uniformly discrete $D_2$-roughly geodesic metric space on which $G$ acts geometrically for $D_2 = D_2(C,D)>0$.
       
    \end{enumerate}

\end{lemma}

\begin{proof}

In (1), the fact that $G \cdot \calM$ is countable and $G$ acts properly by isometries is immediate from the assumptions.

To see in (2) that $G \cdot \go$ is a uniform net, we suppose instead that we have a sequence of pairs of orbit points $a_n,b_n \in G \cdot \go$ with $a_n \neq b_n$ but $d_{\calX}(a_n,b_n) \to 0$.  If $a_n = g_n \cdot \go$ and $b_n = h_n \cdot \go$, then by applying $g_n^{-1}$ to the pair, we get that $d_{\calX}(\go, g_n^{-1} h_n \go) \to 0$, which contradicts properness of the action of $G$ on $\calX$.

We are now done by Lemma \ref{lem:transfer rough geodesic}, since both subsets are uniformly coarsely dense and hence the inclusion map is a uniform rough isometry, meaning we can take a coarse inverse to the inclusion to induce a transitive family of uniform rough geodesics.  This completes the proof of the lemma.

\end{proof}

Finally, we explain how to build an equivariant transitive family of discrete rough geodesics.  We must take a bit of care because torsion elements may fix points.

\begin{lemma}[Equivariance]\label{lem:equivariance for hX}
    Suppose that a group $G$ acts properly by isometries on a countable discrete proper $C$-roughly geodesic space $\calX$.  Then there exists a $G$-equivariant transitive family of discrete rough geodesics for $\calX$.

\end{lemma}
\begin{proof}
        We build a $G$-equivariant transitive family of discrete rough geodesics for $\calX$ as follows.  

        \begin{enumerate}
        \item Fix a basepoint $x_0 \in \calX$ and set $S_n$ to be the closed $n$-sphere around $x_0$ in $\calX$.  By properness and discreteness of $\calX$, each $S_n$ is finite.  So we may recursively enumerate pairs of points $(x,y) \in \calX$ by enumerating the pairs of points in $S_1$, then the unenumerated pairs in $S_2$, and for $n$, the pairs in $S_n$ that were not previously enumerated in $S_1 \cup \cdots \cup S_{n-1}$.

        \item Starting with the first pair $(x_i, x_j)$ from the list in step (1), choose a rough geodesic $\gamma_{i, j}$ between them to be in the equivariant family of rough geodesics. For every $g\in G$, we have now determined the rough geodesic between $(gx_i, gx_j)$. Now move to the next pair on the list from step (1).  If this pair already has a rough geodesic determined by the action, skip it.  If it does not, choose a rough geodesic between the pair and note that this determines, via the action, another set of $G$-translations of rough geodesics in the family.  

        \item Continue in this manner, moving through the list from step (1), choosing rough geodesics and translating them around via the action.  What results after this process is a transitive family of rough geodesics between all pairs of points in $\calX$ which is equivariant under the action of $G,$ so that the action of $G$ on $\calX$ yields an action of $G$ on $\hX.$
        \end{enumerate}

    Note that every pair of points in $\calX$ is at some finite distance and hence is contained in some sphere, so a rough geodesic between them will have been chosen after finitely-many steps.  This completes the proof.
    \end{proof}

The following is an immediate consequence of Lemmas \ref{lem:rough to sparse}, \ref{lem:group to almost}, and \ref{lem:equivariance for hX}:

\begin{cor}\label{cor:equivariant discretization for roughly geodesic spaces}
    Suppose $G$ is a finitely generated group acting properly on a $C$-roughly geodesic space $\calX$ for some $C>0$.  Suppose that one of the following holds:
    \begin{enumerate}
        \item $G$ acts coboundedly on $\calX$ and $\go \in \calX$ with $G \cdot \go \subset \calX$ is $D$-coarsely dense for $D>0$, or
        \item $\calX$ is proper and $\calM \subset \calX$ is a $(D,D)$-net.
    \end{enumerate}
       Then $\calX_G :=G \cdot \go$ (resp., $G \cdot \calM$) with the metric induced from $\calX$ is a proper, discrete, $D_3$-roughly geodesic metric space for $D_3(C,D)>0$ so that:
    \begin{enumerate}
        \item $G$ acts geometrically (resp., properly) on $\calX_G$,
        \item $G$ preserves the (countable) family of $D_3$-rough geodesics, and
        \item The inclusion map $\calX_G \to \calX$ is $G$-equivariant.
    \end{enumerate}
\end{cor}

\subsection{The web graph over a discrete roughly geodesic space} \label{subsec:web graph defined}

We now combine the construction in Definition \ref{defn:web graph} with our discretization results.  The main upshot, compared with Theorem \ref{thm:Harry's bramble}, is that the resulting space is a weighted graph with countable valence and with uniformly bounded edge lengths.

\smallskip

\begin{prop}\label{prop:web graph, body}
     Suppose that $\calX$ is a $D$-discrete space for $D>0$ admitting a countable transitive family $\calP$ of discrete $C$-rough geodesics.  Then $\hX$ is a weighted graph with countable valence so that every edge has a length bounded above by $3C$ and below by $\min\{\frac{1}{2}, \frac{D}{4C}\}$.
\end{prop}

\begin{proof}
    The fact that $\hX$ has countable valence follows from the assumption that $\calP$ is countable.  Moreover, every edge has length bounded above by $3C$ by Lemma \ref{lem:basics of rough geodesics}.

    To see the lower bound, observe that $D$-discreteness (Definition \ref{defn:uniformly discrete spaces}) implies that $d_{\calX}(a,b) \geq D$ for each $a, b\in \calX$. Each pinning edge has length $3C$, so it suffices to control the length of the subdivided $\gamma$-edges.  Each $\gamma$-edge $\gamma_{a,b}$ corresponds to a rough geodesic $g_{a,b}$ of length $n_{a,b}$, and $\gamma_{a,b}$ is then subdivided into $n_{a,b}$ subsegments of length $\frac{d_{\calX}(a,b)}{n_{a,b}}$.  So it suffices to bound this quantity from below.
    
    Observe that if $d_{\calX}(a,b)>3C$, then by Lemma \ref{lem:basics of rough geodesics}, we have $n_{a,b} > 2C$ and hence $\frac{d_{\calX}(a,b)}{n_{a,b}} \geq 1 - \frac{C}{n_{a,b}} > \frac{1}{2}$.  On the other hand, if $d_{\calX}(a,b) < 3C$, then since $n_{a,b}<4C$, it follows that $\frac{d_{\calX}(a,b)}{n_{a,b}} > \frac{D}{4C}$.  This completes the proof. 
\end{proof}

\medskip

\medskip

With these preliminaries established, we can now prove Theorems \ref{thmi:web graph no group} and \ref{thmi:web graph, detailed} from the introduction.  We begin with the former:

\begin{thm}\label{thm:web graph, no equivariance}
    For every $C>0$, there exists a $D=D(C)>0$ so that the following holds.  If $\calX$ is a proper $C$-roughly geodesic metric space, there exists a weighted graph $\hX$ with countable valence and edge lengths uniformly bounded away from $0$ such that there is a $D$-rough isometry $\calX \to \hX$.
\end{thm}

\begin{proof}
    By Lemma \ref{lem:rough to sparse}, $\calX$ contains a $(C,9C)$-net $\calY$ which is a $D$-roughly geodesic $C$-discrete metric space when endowed with the metric induced from $\calX$.  The theorem now follows from Proposition \ref{prop:web graph, body} combining the maps $\widehat{Y} \to \calY \to \calX$.
\end{proof}

Similarly, we get an equivariant version with respect to a fixed finitely generated group:

\begin{thm}\label{thm:web graph, with equivariance}
    Let $\calX$ be a $C$-roughly geodesic space and $G<\Isom(\calX)$ a finitely-generated group acting properly on $\calX$.  Then there exists a $D= D(C,G)>0$ and a countable weighted graph $\hX_G$ with countable valence on which $G$ acts properly by graph automorphisms, and a $G$-equivariant $D$-rough isometry $\calX \to \hX_G$.  Moreover, if the $G$ action is also cobounded, then the $G$-action on $\hX$ is geometric and $\hX$ is uniformly discrete.
\end{thm}

\begin{proof}
   By Corollary \ref{cor:equivariant discretization for roughly geodesic spaces}, there is a $G$-equivariant discretization $\calX_G$ of $\calX$ with a countable equivariant family of discrete $C$-rough geodesics, and a $G$-equivariant uniform rough isometry $\calX_G \to \calX$.  By Proposition \ref{prop:web graph, body}, the web graph $\hX_G$ is a graph with the desired combinatorial properties.  Finally, Lemma \ref{lem:individual equivariance} provides the rest of the equivariance statement.  In particular, we can take the composition of $G$-equivariant uniform rough isometries $\hX_G \to \calX_G \to \calX$, completing the proof.
\end{proof}

\subsection{Example: Web graphs for $\Z^2$ and $\R^2$}\label{subsec:Z^2 and R^2}

We pause to make a brief observation about the web graphs and brambles for $\Z^2$ and $\R^2$, respectively.

When the ambient space $\calX$ is geodesic, one can define a map $\pi:\hX \to \calX$ from any web graph back to the $\calX$ by sending $\gamma$-edges to geodesics and pinning edges to the geodesics between their endpoints (if geodesics are not unique, one has to make a choice).  This map is already interesting in the cases of $\Z^2$ and $\R^2$.

Let $\hX_{\Z^2}$ denote the web graph construction applied to the standard integer lattice $\Z^2 \subset \R^2$ with the induced Euclidean metric.  Here, we take the initial transitive family $\calP_0$ of rough geodesics in $\R^2$ to be the (unique) geodesics between their endpoints, and then push these to a transitive family $\calP$ of discrete rough geodesics in $\Z^2$ by the inverse rough isometry $\R^2 \to \Z^2$ (which, roughly, just chooses a nearby lattice point in $\Z^2$ for each point in $\R^2$).  Consider the map $\pi:\hX_{\Z^2}\to \R^2$ as defined above.

\begin{prop}\label{prop:rational}
    Every point $(x,y) \in \pi(\hX_{\Z^2})$ has the property that $\frac{x}{y}$ is rational.  In particular, $\pi:\hX_{\Z^2} \to \R^2$ is not surjective.
\end{prop}

\begin{proof}
    This follows from some elementary observations about lines in $\R^2$ between points with rational coordinates.

    We first claim that the image under $\pi$ of every pinning vertex has rational coordinates.  Let $(n,m), (k,l) \in \Z^2$ and let $\gamma$ be the geodesic between them (and hence the image under $\pi$ of the $\gamma$-edge between them).  Let $N$ be the number of steps in the chosen rough geodesic between $(n,m)$ and $(k,l)$ in the construction of $\hX_{\Z^2}$.  Let $(a,b)$ be the image under $\pi$ of the first pinning vertex, and set $\Delta x = a-n$ and $\Delta_y = b-m$.  Then $N \cdot \Delta x = k-n$ and $N \cdot \Delta y = l-m$.  In particular, both $\Delta x $ and $\Delta y$ are rational, implying $a$ and $b$ are also rational.  A simple inductive argument confirms that the remaining pinning vertices along $\gamma$ have rational coordinates, as the change in the $x$-coordinate of the 2nd pinning vertex from $(a,b)$ is still $\Delta x$, etc.

    Hence the image under $\pi$ of every vertex has rational coordinates and it suffices to prove that points along lines between points with rational endpoints have rational coordinate ratios.
    
    Suppose that $\sigma$ is the line between two points $(r,s)$ and $(p,q)$ with rational coordinates.  We claim that every point $(x,y) \in \sigma$ satisfies $\frac{x}{y}$ is rational.  For this, observe that, by applying the rational translation $(-r,-s)$, we may assume that $(r,s) = (0,0)$ is the origin and that the other point $(p,q)$ has rational coordinates.

    The line $\sigma$ between $(0,0)$ and $(p,q)$ has vector form $\sigma(t) = t\langle p,q\rangle$.  Hence every point along $\sigma$ has ratio $\frac{q}{p}$.  This completes the proof.
    
\end{proof}

\section{Rough similarities and their invariants} \label{sec:rough similarity transfer}

In this section, we prove Theorem \ref{thmi:transfer} and Corollary \ref{cor:space of metrics}.  These regard the space $\calD(G)$ of geometric actions of a group $G$, as discussed in Subsection \ref{subsec:web graph intro}, following \cite{furman2002coarse, reyes2022space, cantrell2025manhattan, ding2026growth}.

The section proceeds as follows.  First we establish some basic facts about rough similarities, uniformizing the notion from the literature.  A useful result here is that every rough similarity is the composition of a rough isometry and the scaling of a metric (Lemma \ref{lem:rough sim decomp}).

Then we prove the items of Theorem \ref{thmi:transfer} one item at a time.  Most of the work goes into showing that these properties are invariants of rough isometries, as their invariance under scaling is straightforward, with invariance of the asymptotically CAT(0) property being the most involved.

\subsection{Basics of rough similarities}

The first step is formalizing the definition of rough similarity in the literature, e.g. \cite[Paragraph before Definition 1.1]{reyes2022space}, \cite[Beginning of Subsection 1.2]{ding2026growth}, \cite[Bottom of page 1]{le2024rough}. For our purposes, it will be convenient to work with the following definition, which we prove is equivalent to what appears in the literature in Lemma \ref{lem:rough similarity, map}.

The following definition is identical to the one from \cite{le2024rough}:

\begin{definition}\label{defn:rough similarity}
    Given two metric spaces $(\calX,d_{\calX})$ and $(\calY,d_{\calY})$ and positive constants $A,C>0$, a map $\phi:\calX \to \calY$ is a $(A,C)$-\textbf{\em rough similarity} if for all $a,b \in \calX$, we have $|A \cdot d_{\calX}(a,b) - d_{\calY}(\phi(a),\phi(b))|<C$.
\end{definition}

As we are working with groups, we need a weak equivariance property:

\begin{definition}\label{defn:rough sim equivariance}
     Suppose that $G$ acts geometrically on two metric spaces $(\calX,d_{\calX})$ and $(\calY,d_{\calY})$ and that $A,C>0$.  An $(A,C)$-rough similarity $\phi:\calX \to \calY$ is \textbf{\em weakly $G$-equivariant} if for all $g \in G$ and $a \in \calX$, we have $|A \cdot d_{\calX}(a,g\cdot a) - d_{\calY}(\phi(a), g \cdot \phi(a))|<C$.
\end{definition}

The following is immediate from the definition, as equivariant rough isometries are rough similarities with $A=1$.

\begin{lemma}\label{lem:rough iso to rough similar}
    Rough isometries are rough similarities and $G$-equivariant rough isometries are (weakly) $G$-equivariant rough similarities.
\end{lemma}

We now prove that our definition of a weakly $G$-equivariant rough similarity is equivalent to the definitions related to spaces of geometric actions for groups from \cite{reyes2022space, DDZ}.  Their definition appears in the latter half of the statement of the following lemma.

\begin{lemma} \label{lem:rough similarity, map}
    Suppose that $G$ acts geometrically on two metric spaces $(\calX,d_{\calX})$ and $(\calY,d_{\calY})$.  Then $(\calX,d_{\calX})$ and $(\calY,d_{\calY})$ are weakly $G$-equivariantly roughly similar if and only if for any $x \in \calX$ and $y \in \calY$ there exist constants $A,B>0$ so that for all $g \in G$ we have $|A\cdot d_{\calX}(x, g \cdot x) - d_{\calY}(y, g \cdot y)|<B$.
\end{lemma}

\begin{proof}

    We first prove the backward implication.  Let $x \in \calX$, $y \in \calY$, and let $A,C>0$ be positive constants so that $|A \cdot d_{\calX}(x, g \cdot x) - d_{\calY}(y, g \cdot y)|<C$ for all $g \in G$.  Let $D>0$ be the coarse density constant for the orbit $G \cdot x \subset \calX$.

    Define a map $\phi:\calX \to \calY$ as follows.  Set $\phi(x) = y$.  For each $z \in \calX - \{x\}$, choose an element $g_z \in G$ so that $z \in \calN_D(g_z \cdot x)$.  Define $\phi(z) = g_z \cdot \phi(x) = g_z \cdot y$.

    We claim that we can take $A$ as the multiplicative constant and $4AD + C$ as the additive constant in Definitions \ref{defn:rough similarity} and \ref{defn:rough sim equivariance}.  For the rough similarity property, if $a,b \in \calX$, then we can compute an upper bound
    \begin{eqnarray*}
      A d_{\calX}(a,b) - d_
      \calY(\phi(a),\phi(b)) &=& A  d_{\calX}(a,b) - d_\calY(g_a y, g_b y)\\
        &\leq& A(d_{\calX}(a,g_a x) + d_{\calX}(b,g_b x) + d_{\calX}(g_a  x, g_b  x))\\
        &&+ d_{\calY}(g_b^{-1}  g_a  y, y)\\
        &\leq& A \cdot 2D + A  d_{\calX}(g_b^{-1}  g_a  x, x) - d_{\calY}(g_b^{-1}  g_a  y,y)\\
        &\leq& 2AD + C.
    \end{eqnarray*}

    On the other hand, we similarly obtain a lower bound as follows:
    \begin{eqnarray*}
        Ad_{\calX}(a,b) - d_\calY(\phi(a), \phi(b)) & =& Ad_{\calX}(a,b) - d_{\calY}(g_ay, g_by)\\
        &\geq& A(d_{\calX}(g_b^{-1}g_ax,x) - 2D) - d_\calY(g_b^{-1}g_ay,y)\\
        &=& Ad_{\calX}(g_b^{-1}g_ax,x) - d_\calY(g_b^{-1}g_ay,y) - 2AD\\
        &\geq& -C - 2AD = -(2AD+C).
    \end{eqnarray*}

Now for weak $G$-equivariance, let $a \in \calX$ and $g \in G$.  We compute an upper bound and leave the lower bound for the reader, since it is similar to the above proof.  For the computation, observe that $d_{\calX}(g\cdot g_ax, g_{ga}x) < 2D$ because $ga \in \calN_D(g_{ga}x)$ by definition of $g_{ga}$, while $a \in \calN_D(g_ax)$ and hence $ga \in \calN_D(g \cdot g_a x)$.  With this observation in hand, we see that:

\begin{eqnarray*}
    Ad_{\calX}(a,ga) - d_{\calY}(\phi(a), g \phi(a))&=& Ad_{\calX}(a,ga) - d_{\calY}(g_ay, g \cdot g_a y)\\
    &\leq& A(d_{\calX}(a,g_a x) + d_{\calX}(g_a x, g \cdot g_a x) + d_{\calX}(g\cdot g_ax, g_{ga}x)\\
    && d_{\calX}(ga, g_{ga}x)) - d_{\calY}(g_ay, g\cdot g_a y)\\
    &\leq& 4AD + Ad_{\calX}(g_ax, g\cdot g_ax) - d_{\calY}(g_a y, g\cdot g_ay)\\
    &\leq& 4AD + C.
\end{eqnarray*}

This completes the proof of the backward implication.

\medskip
For the forward implication, suppose that $\phi:\calX \to \calY$ is a weakly $G$-equivariant rough similarity for positive constants $A,C>0$.  Let $x \in \calX$, $y \in \calY$, and $g \in G$.  Set $D = d_{\calY}(y, \phi(x))$.  We claim that $(\calX, d_{\calX})$ and $(\calY, d_{\calY})$ are roughly similar for multiplicative constant $A$ and additive constant $C+2D$.  We prove the upper bound and leave the lower bound for the reader.

First, observe that $d_{\calY}(y, gy) \geq d_{\calY}(\phi(x), g\phi(x)) - 2D$ and hence we see that
\begin{eqnarray*}
    A d_{\calX}(x,gx) - d_{\calY}(y,gy) &\leq& Ad_{\calX}(x,gx) - (d_{\calY}(\phi(x), g\phi(x)) - 2D)\\
    &=& Ad_{\calX}(x,gx) - d_{\calY}(\phi(x), g\phi(x))  +2D\\
    &\leq& C + 2D.
\end{eqnarray*}

The lower bound follows from a similar computation, completing the proof.

    
\end{proof}

\begin{remark}
    It is unclear if one can upgrade weak equivariance of $\phi$ to a genuine equivariance in the above lemma.  The issue is in defining the map $\phi$ in the backwards direction when the action of $G$ on $\calX$ is not free.
\end{remark}

We now prove a result characterizing rough similarities.  For this, given a metric space $(\calX, d_{\calX})$, we say that another metric $d'_{\calX}$ is a \textbf{\em scaling} of $d_{\calX}$ if there is some positive constant $A>0$ so that $d_{\calX} = A \cdot d'_{\calX}$.  Note that metrics differing by a scaling by $A>0$ are $(A,0)$-roughly similar.

\begin{lemma}\label{lem:rough sim decomp}
    Every (weakly equivariant) rough similarity is the composition of a scaling map and a (weakly equivariant) rough isometry.
\end{lemma}
    
\begin{proof}
    Let $\phi:(\calX, d_{\calX} \to (\calY,d_{\calY})$ be a $(A,C)$-rough similarity for $A,C>0$.  Let $d'_{\calX} = A \cdot d_{\calX}$.  Then $\phi$ induces a map $\phi':(\calX, d'_{\calX}) \to (\calY,d_{\calY})$ given by $\phi'(a) = \phi(a)$ which is a $(1,C)$-rough isometry because $|d'_{\calX}(a,b) - d_{\calY}(\phi(a), \phi(b))| = |Ad_{\calX}(a,b) - d_{\calY}(\phi(a),\phi(b)|<C$ for any $a,b \in \calX$.  So if we write $\phi_A:(\calX, d_{\calX}) \to (\calX, d'_{\calX})$ as the scaling map, then $\phi:(\calX, d_{\calX}) \to (\calY, d_{\calY})$ decomposes as $\phi = \phi' \circ \phi_A$, as claimed.  Moreover, when $G$ acts geometrically on $(\calX,d_{\calX})$ and $(\calY, d_{\calY})$, weak equivariance is immediate by the same argument replacing $b$ with $ga$ for $g \in G$ .
\end{proof}

Finally, we need to the following basic observation:

\begin{lemma}\label{lem:rough sim quasi}
    Rough similarities are quasi-isometries.
\end{lemma}

\begin{proof}
    The lemma follows immediately from Lemma \ref{lem:rough sim decomp}\, the fact that scaling maps and rough isometries are quasi-isometries, and the fact that the composition of a quasi-isometry is a quasi-isometry.  This completes the proof.
\end{proof}

With these lemmas in hand, we can move onto proving Theorem \ref{thmi:transfer} by showing that each property is invariant under scaling maps and rough isometries.

\subsection{Invariance of strong contraction}

We now prove item (1) of Theorem \ref{thmi:transfer}, namely that rough similarities preserve the property that Morse subsets are strong contracting.

\begin{prop}\label{prop:Morse implies contracting under qi}
Let $\calX,\calY$ be $D$-roughly geodesic spaces for $D\geq 0$ and $\phi:\calX \to \calY$ a $(A,C)$-rough isometry for $A,C>0$.  If $\calY$ satisfies property (MSC) (resp., (SSC)), then so does $\calX$. 
\end{prop}

\begin{proof}

    By Lemmas \ref{lem:rough sim decomp} and \ref{lem:rough sim quasi}, plus the fact that the Morse property is a quasi-isometry invariant, it suffices to prove the statement of this proposition separately for scaling maps and rough isometries.  Since the former is clear, it suffices to deal with rough isometries.

    For simplicity, assume that $\calX,\calY$ are $C$-roughly geodesic and that $\phi:\calX \to \calY$ is a $(1,C)$-rough isometry.
    
    Let $Z \subset \calX$ be a $N$-Morse subset (resp., $N$-stable) for some Morse gauge $N$.  Suppose $B_{R}(p)$ is an $R$-ball in $\calX$ disjoint from $Z$ centered at a point $p \in \calX$.  We want to show that the $1$-closest point projection $\pi_{Z}: \calX \to Z$ is strongly contracting.

    We may assume that $R - 8C > 0$, otherwise we are done.  By Lemma \ref{lem:contracting, smaller ball}, it suffices to show that $B_{R-8C}(p)$ has a bounded projection to $Z$, independent of $R$. Let $a,b \in B_{R-8C}(p)$ be so that $\diam_\calX \Big(\pi_{Z}\big(B_{R-8C}(p)\big)\Big) = d_\calY\big(\pi_{Z}(a), \pi_{Z}(b)\big)$.

    Since $\phi:X \to \calY$ is a $(1,C)$ quasi-isometry, observe that $d_\calX(\phi^{-1} \circ \phi(x),x)<2C$ for any $x \in \calX$.  Hence we get that $\phi\big(B_{R-8C}(p)\big) \subset B_{R-4C}\big(\phi(p)\big)$ and $B_{R-4C}\big(\phi(p)\big) \cap \phi(Z) = \emptyset$.

    Since $\phi(Z)$ is Morse (resp., stable) and $\calY$ satisfies (MSC) (resp., (SSC)), there exists $D$ depending only on $C$ and the Morse gauge of $Z$ so that if $\ha =\phi(a)$ and $\hb = \phi(b)$,  then $\diam_\calY\big(\pi_{\phi(Z)}(\ha)\cup\pi_{\phi(Z)}(\hb)\big)<D$.  Let $\ha' \in \pi_{\phi(Z)}(\ha)$ and $\hb' \in \pi_{\phi(Z)}(\hb)$, and let $a' \in \phi^{-1}(\ha')$ and $b' \in \phi^{-1}(\hb')$ be in the preimages of $\ha', \hb'$, so that $a', b' \in Z$ by definition.

    Since $\phi$ is a $C$-rough isometry, we have $d_\calX(a',b') < D + C$.  On the other hand, we have that $|d_\calY\big(\ha, \phi(Z)\big) - d_\calX(a, Z)|<C$, and since $\ha' \in \pi_{\phi(Z)}(\ha)$, we get

    \begin{eqnarray*}
        |d_\calX(a, Z) - d_\calX(a, a')| &\leq& |d_\calX(a,Z) - d_\calY(\ha,\ha') + d_\calY(\ha, \ha') - d_\calX(a,a')|\\
        &\leq& |d_\calX(a,Z) - d_\calY(\ha,\ha')| + |d_\calY(\ha, \ha') - d_\calX(a,a')|\\
        &\leq& C+1 + C 
    \end{eqnarray*}
   
    This says that $a'$ is a $(2C+1)$-closest point projection of $a$ to $Z$, and hence is $\delta$-close to some $1$-closest point projection by Lemma \ref{lem:almost cpp}, for $\delta= \delta(C)>0$.  Since the same statement holds for $b,b'$, this completes the proof.

\end{proof}

\subsection{Invariance of coarse Helly property} \label{subsec:coarsely Helly proof}

The reader may recall Definition \ref{defn:coarsely Helly} of the coarsely Helly property (see e.g.,\cite{chalopin2025helly}).

\begin{prop}\label{prop:coarsely helly}
    Let $\phi:\calX\to \calY$ be a $(A,C)$-rough similarity between metric spaces for $A,C\geq 0$.  If $\calY$ is $R$-coarsely Helly, then $\calX$ is $(AR+2C)$-coarsely Helly.
\end{prop}

    \begin{proof}

    By Lemma \ref{lem:rough sim decomp}, it suffices to prove the statement separately for scaling maps and rough isometries.  The argument for scaling maps is clear, where one replaces the Helly constant $R$ with $AR$ when $A$ is the scaling constant.  So we prove the statement for rough isometries, and we obtain the $AR+C$ constant in the statement by combining the two.
    
        Let $\phi:\calX \to \calY$ be a $C$-rough isometry.  Let $B_1, \dots, B_n \subset \calX$ be pairwise intersecting metric balls in $\calX$, with $B_i = B(p_i, r_i)$.  Let $x_{i,j} \in B_i \cap B_j$ denote a point in the intersection for each $i \neq j$.

        For each $i$, set $\hB_i = \phi(B_i)$.  Then $\hB_i \subset B(\phi(p_i), r_i + C) = : \hB'_i$ for each $i$, and hence $\phi(x_{i,j}) \in \hB'_i \cap \hB'_j$ for all $i \neq j$.  Hence if $\calY$ is $R$-coarsely Helly, there exists $\displaystyle z \in \bigcap_i \calN_R(\hB'_i)$.  It follows that $d_Y(z, \phi(p_i)) < r_i + C + R$ for each $i$.  Apply the $C$-rough isometric coarse inverse $\phi^{-1}:\calY \to \calX$, we get for each $i$ that
        $$d_{\calX}(\phi^{-1}(z), \phi(p_i)) \leq d_{\calX}(\phi^{-1}(z), p_i) +C< r_i + 2C + R$$
        and hence that
        $$\phi^{-1}(z) \in \bigcap_i \calN_{R+2C}(B_i).$$
        This shows that $\calX$ is $R+2C$-coarsely Helly, as required.
    \end{proof}

\subsection{Asymptotically CAT(0) spaces, basic definitions} \label{subsec:asymp CAT(0) defn}

We next turn to proving invariance of the asymptotically CAT(0) property under rough similarities.  This part will be more involved than the others and require some background.

\smallskip

Asymptotically CAT(0) spaces were introduced by Kar in her thesis \cite{Kar_asymp,Kar_thesis}.  Kar worked with geodesic spaces, and her original definition required that the asymptotic cones of a space $\calX$ all be CAT(0). She proved that this was equivalent to metric balls in $\calX$ satisfying the CAT(0) inequality up to a sublinear error in the radius of the ball \cite[Theorem A]{Kar_asymp} (see Definition \ref{defn:asymp condition}).  The paper \cite{DMS_FJ} introduced a variant this condition which works nicely for roughly geodesic spaces.  This variant is ostensibly stronger (see Remark \ref{rem:asymp CAT(0) differences}), and the condition we will work with in this paper is a variant designed for roughly geodesic spaces that is equivalent to Kar's definition when the space is geodesic.

In a geodesic space $\calX$, the usual definition of CAT(0) involves a \emph{comparison triangle}: the one takes a geodesic triangle $\Delta$ between points $a,b,c \in \calX$ and obtains a Euclidean triangle $\overline{\Delta}$ with vertices $\oa,\ob,\oc$.  Given points $p,q$ on different edges of $\Delta$, say $p$ lies between $a,b$ and $q$ between $a,c$, one chooses \emph{comparison points} $\op$ and $\oq$ on the corresponding edges of $\overline{\Delta}$, satisfying that the Euclidean distance between $\op$ and $\oa,\ob$ is the same as $\calX$ distance between $p$ and $a,b$, and similarly for $q,a,c$.

When $\calX$ is a $C$-roughly geodesic space, one takes needs a rougher notion of comparison points in order to develop a sublinear generalization of the CAT(0) property.  Formally, we say $\op \in [\oa, \ob] \subset \mathbb{R}^2$ is a \emph{$C$-comparison point} if $\displaystyle |d_{\calX}(a,p) - d_{\mathbb{R}^2}(\oa, \op)| \leq  C$.

We can now simultaneously state the version of the sublinear CAT(0) property that we use in this paper, where Kar's geodesic version \cite[Definition 1]{Kar_asymp} is when $C=0$:

\begin{definition}[$\kappa$-CAT(0) condition] \label{defn:asymp condition}
Suppose that $\calX$ is a metric space and that $\kappa$ is a sublinear, non-decreasing function.  A triangle $\Delta \subset \calX$ of $C$-rough geodesics satisfies the \textbf{CAT(0) condition up to $\kappa$} if the following holds.  Let $r>0$, $\go \in \calX$, and $a,b,c \in B_r(\go)$ be vertices of a triangle $\Delta$ with $p,q \in \Delta$, then for $C$-comparison points $\op, \oq$ on a comparison triangle $\bar{\Delta}\subset\R^2$ for $\Delta$, we have
$$d_{\calX}(p,q) \leq d_{\mathbb R^2}(\op, \oq)  + \kappa(r).$$

\end{definition}


We can now state the definition of an asymptotically CAT(0) space for roughly geodesic spaces.  We refer to it as ``weak'' because the definition in \cite{DMS_FJ} is ostensibly stronger, see Remark \ref{rem:asymp CAT(0) differences}.

\begin{definition}[$\kappa$-CAT(0) spaces]\label{defn:asymp CAT0}
    Let $C>0$.  We say a $C$-roughly geodesic metric space $X$ is \textbf{weakly asymptotically CAT(0)} if there exists a sublinear function $\kappa$ so that every triangle $\Delta$ of $C$-rough geodesics satisfies the CAT(0) condition up to $\kappa$.
\end{definition}

\begin{remark} \label{rem:asymp CAT(0) differences}
    Note that Definition \ref{defn:asymp CAT0} appears to be weaker than \cite[Definition 3.8]{DMS_FJ}, as it only requires a sublinear bound in the diameter of the triangle, instead of in the minimum of the distance of the comparison points to their edge's endpoints.  This latter condition proved useful in the applications in \cite{DMS_FJ}, but it is unclear whether it was strictly necessary.  For instance, in \cite{DMS_FJ}, the authors prove that roughly geodesic spaces satisfying \cite[Definition 3.8]{DMS_FJ} have contractible Rips complexes, but this follows for geodesic spaces satisfying Kar's Definition \ref{defn:asymp CAT0} by work of Zaremsky \cite[Theorem 6.2]{Zaremsky_contract}, whose proof likely goes through for roughly geodesic spaces satisfying Definition \ref{defn:asymp CAT0}.  Moreover, we suspect that the arguments in the proof of the compactification of and $\calZ$-structure for roughly geodesic spaces satisfying \cite[Definition 3.8]{DMS_FJ} likely go through for spaces satisfying Definition \ref{defn:asymp CAT0} (plus the additional assumption of finite Assuad--Nagata dimension required in \cite{DMS_FJ}).
\end{remark}

\subsection{Asymptotic cones of weakly asymptotically CAT(0) roughly geodesic spaces}\label{subsection: asymptotic-cones}

Kar's original definition of (weakly) asymptotically CAT(0) was in terms of CAT(0) asymptotic cones.  The main goal of this subsection, Theorem \ref{thm:asymp CAT(0) cones}, is a rough geodesic version of \cite[Theorem A]{Kar_asymp}.  We prove that for a roughly geodesic space, that the property of being a weakly asymptotically CAT(0) (Definition \ref{defn:asymp CAT0}) is equivalent to having every asymptotic cone being CAT(0).  With this result in hand, some straightforward observations will show that web graphs are asymptotically CAT(0) in the sense of \cite[Definition 1]{Kar_asymp}; see Subsection \ref{subsec:asymp CAT(0) proof} below.  See Subsection \ref{subsec:asymptotic-cones background} for background on asymptotic cones.

\smallskip
For the rest of this subsection, let $(\calX,d_\calX)$ be a $C$-roughly geodesic space for $C\geq 0$.  Let $\omega$ be a nonprincipal ultrafilter on $\mathbb{N}$.  Fix a base sequence $(\go_n) \subset \calX$ and let $(\lambda_n)$ be any sequence of positive real numbers with $\lim_{n\to \infty} \lambda_n = \infty$.  We denote the \textbf{asymptotic cone} of $\calX$ with respect to this set up by $\XO = \mathrm{Cone}^{\omega}(\calX, (\go_n), \frac{d_{\calX}}{(\lambda_n)})$, where $\frac{d_{\calX}}{(\lambda_n)}$ denotes the $\omega$-limit of the metric $d_{\calX}$ on $\calX$ rescaled by $\frac{1}{\lambda_n}$.

\smallskip
Our first lemma is a straight-forward observation about asymptotic cones of roughly geodesic spaces:

\begin{lemma} \label{lem:cone geodesic}
    If $\calX$ is a $C$-roughly geodesic space, then any asymptotic cone $\XO$ is a geodesic metric space, where every pair of points is connected by a geodesic that is an $\omega$-limit of $C$-rough geodesics.
\end{lemma}

\begin{proof}
    Let $(a_n), (b_n) \in \XO$ and for each $n$, let $\gamma_n$ be a $C$-rough geodesic between $a_n,b_n$ in $\calX$.  Denote by $\gamma$ the $\omega$-ultralimit of the $\gamma_n$ (see e.g. \cite[Definition 10.50]{drutu2026geometric}).  Let $(c_n) \in \gamma$, so that $c_n \in \gamma_n$ for each $n$.  Then
    \begin{eqnarray*}
        d_{\XO}((a_n),(b_n)) &=& \lim_{\omega}\frac{1}{\lambda_n}d_{\calX}(a_n,b_n)\\
        &\geq& \lim_{\omega}\frac{1}{\lambda_n}\left(d_{\calX}(a_n,c_n) + d_{\calX}(c_n,b_n) - C\right)\\
        &=& \lim_{\omega}\frac{1}{\lambda_n}\left(d_{\calX}(a_n,c_n) + d_{\calX}(c_n,b_n)\right)\\
        &=& d_{\XO}((a_n), (c_n)) + d_{\XO}((c_n), (b_n)).
    \end{eqnarray*}
    This completes the proof.
\end{proof}

Our next lemma shows that, when $\calX$ satisfies Definition \ref{defn:asymp CAT0}, every geodesic triangle of rough geodesics limits in $\XO$ to triangles of geodesics satisfying the CAT(0) comparison property.  Our proof is slightly different from Kar's \cite[Theorem 8]{Kar_asymp} (which uses the CAT(0) 4-point condition), but the principle is the same, namely that sublinear errors vanish under rescaling.

\begin{lemma}\label{lem:limit CAT(0)}
    Suppose $\calX$ is a $C$-roughly geodesic space satisfying Definition \ref{defn:asymp CAT0}.  Then every triangle of $C$-rough geodesics limits to a triangle in $\XO$ satisfying the CAT(0) inequality. 
\end{lemma}

\begin{proof}
    Let $(a_n),(b_n),(c_n) \in \XO$.  By Lemma \ref{lem:cone geodesic}, any sequence of triangles $\Delta_n$ of $C$-rough geodesics between these points limits to a geodesic triangle $\Delta$ in $\XO$.  Let $(p_n), (q_n) \in \Delta$, without loss of generality, with $(p_n)$ on the side between $(a_n)$ and $(b_n)$, and $(q_n)$ similarly between $(a_n)$ and $(c_n)$.  For each $n$, let $\overline{\Delta}_n$ be a comparison triangle in $\mathbb{R}^2$ and $\overline{p_n}, \overline{q_n}$ be $C$-comparison points.  
    
    Since every asymptotic cone of $\mathbb{R}^2$ is isometric to $\mathbb{R}^2$ (see e.g., \cite[Remark 10.67]{drutu2026geometric}), the argument in Lemma \ref{lem:cone geodesic} shows that $(\overline{\Delta}_n)$ limit to a comparison triangle for $(a_n),(b_n),(c_n)$ and that the  the sequences $(\overline{p_n}), (\overline{q_n})$ of $C$-comparison points limit to comparison points for $(p_n)$ and $(q_n)$.

    Then supposing that $\calX$ satisfies Definition \ref{defn:asymp CAT0} with sublinear function $\kappa$, we can compute:
    \begin{eqnarray*}
        d_{\XO}((p_n), (q_n)) &=& \lim_{\omega} \frac{1}{\lambda_n}\left(d_{\calX}(p_n,q_n)\right)\\
        &\leq& \lim_{\omega} \frac{1}{\lambda_n}\left(d_{\mathbb{R}^2}(\overline{p_n},\overline{q_n}) + \kappa\left(\max \{d_{\calX}(a_n,b_n), d_{\calX}(a_n,c_n), d_{\calX}(b_n,c_n)\}\right)\right)\\
        &=& d_{\left(\mathbb{R}^2\right)^{\omega}}((\overline{p_n}),(\overline{q_n})) + \lim_{\omega} \frac{\kappa\left(\diam(\overline{\Delta}_n)\right)}{\lambda_n}.
    \end{eqnarray*}
    On the other hand,
  $$
        \lim_{\omega} \frac{\kappa\left(\diam(\overline{\Delta}_n)\right)}{\lambda_n}= \lim_{\omega} \frac{\kappa\left(\diam(\overline{\Delta}_n)\right)}{\diam(\overline{\Delta}_n)}\cdot \frac{\diam(\overline{\Delta}_n)}{\lambda_n}
    $$
    and this limit is $0$ because the first term is $0$  because $\kappa$ is sublinear, while the second term is equal to $\diam_{\left(\mathbb{R}^2\right)^{\omega}}(\overline{\Delta})$, which is finite.  This completes the proof.
\end{proof}

Finally, we show that geodesics in $\calX^{\omega}$ are limits of $C$-rough geodesics:

\begin{lemma}\label{lem:unique geodesic cone}
    Suppose $\calX$ is a $C$-roughly geodesic space satisfying Definition \ref{defn:asymp CAT0}. Then $\XO$ is uniquely geodesic.  In particular, every geodesic in $\XO$ is the limit of a sequence of $C$-rough geodesics.
\end{lemma}

\begin{proof}
    Let $\gamma$ be any geodesic in $\XO$ between points $(a_n), (b_n) \in \XO$, not necessarily a limit of rough geodesics.  Let $(c_n) \in \gamma$.  For each $n$, consider the triangle $\Delta_n$ of rough geodesics in $\calX$ between $a_n,b_n,c_n$ and observe that the $\Delta_n$ limit to a geodesic triangle by Lemma \ref{lem:cone geodesic}.  Moreover, this triangle satisfies the CAT(0) inequality by Lemma \ref{lem:limit CAT(0)}.  However, $(c_n)$ is on a geodesic between $(a_n)$ and $(b_n)$, so the geodesic triangle must be degenerate.  This implies that the side of $\Delta$ between $(a_n)$ and $(b_n)$ contains $(c_n)$ and hence coincides with $\gamma$, as our choice of $(c_n)$ was arbitrary.  This completes the proof.
\end{proof}

Combining Lemmas \ref{lem:cone geodesic}, \ref{lem:limit CAT(0)}, and \ref{lem:unique geodesic cone} gives the forward direction of the following theorem, while the backwards direction follows from \cite[Theorem 8]{Kar_asymp}:

\begin{thm}\label{thm:asymp CAT(0) cones}
    Let $\calX$ be a roughly geodesic space.  Then $\calX$ satisfies Definition \ref{defn:asymp CAT0} if and only if every asymptotic cone of $\calX$ is CAT(0).
\end{thm}

\begin{proof}

    As noted before the statement, it suffices to prove the backwards direction.   On the other hand, the backwards direction follows almost verbatim from Kar's argument in \cite[Theorem 8]{Kar_asymp}.  The only change needed is to observe that the sequence of roughly geodesic triangles in $\calX$ in the analogue of her argument converges to a geodesic triangle in any asymptotic cone by Lemma \ref{lem:cone geodesic}.  We leave checking the details to the reader.

\end{proof}

\subsection{Invariance of the asymptotically CAT(0) property} \label{subsec:asymp CAT(0) proof}

We prove item (1) of Theorem \ref{thmi:transfer} by proving the following more general theorem:

\begin{thm}\label{thm:asymp CAT(0) qi invariant} 
    Let $\calX$ be a $C$-roughly geodesic weakly asymptotically CAT(0) space and $\calY$ a $C$-roughly geodesic space admitting a $(A,C)$-rough similarity $\phi:\calX \to \calY$.  Then $\calY$ is weakly asymptotically CAT(0).  Moreover, if $\calY$ is geodesic, then geodesic triangles in $\calY$ satisfy the CAT(0) condition up to a sublinear error, as in Definition \ref{defn:asymp condition}.
\end{thm}

\begin{proof}
By Lemma \ref{lem:rough sim decomp}, it suffices to show invariance of the property independently for metric scalings and rough isometries.  The former is straightforward, as scaling the inputs and outputs of a sublinear function results in a sublinear function.  So assume that $\phi:\calX \to \calY$ is a $C$-rough isometry.

    By Theorem \ref{thm:asymp CAT(0) cones}, every asymptotic cone of $\calX$ is CAT(0).  Moreover, the $(1,C)$-quasi-isometry $\phi:\calX \to \calY$ induces an isometry at the level of cones.  This is because $(K,C)$-quasi-isometries induce $K$-bilipschitz maps (see e.g.,\cite[Lemma 4]{Kar_asymp} or \cite[Lemma 7.69]{drutu2026geometric}).  Since isometries preserve the property of being CAT(0), the rest of the statement (including the ``moreover part'') follows from Theorem \ref{thm:asymp CAT(0) cones} when $\calY$ is roughly geodesic.  When $\calY$ is geodesic, then \cite[Theorem A]{Kar_asymp} shows that the interior sublinear CAT(0) property is equivalent to having CAT(0) asymptotic cones when the space is geodesic.  This completes the proof.
\end{proof}

\section{Applications to genericity and growth tightness} \label{sec:applications} 
In this section, we prove some corollaries of our main theorems.  Some of these corollaries are analogs of \cite[Theorems E and I]{sisto2024morse} for certain $d_p$ metrics on locally quasicubical spaces. Another is an analog of \cite[Theorem B]{DDZ} for certain $d_p$ metrics.

We pause briefly to observe that rough isometries preserve critical exponents, thereby allowing us to use our web graph construction to compute growths:

\begin{lemma}\label{lem:relative_growth_almost_isometries}
    Let $G$ act on $\calX$ properly, let $A\subset G$ be a subset, and suppose that $f: \calX \rightarrow \calY$ is a $G$-equivariant $C$-rough isometry.  Then $\omega_{\calY}(A)=\omega_{\calX}(A).$
\end{lemma}
\begin{proof}
    Since $f$ is a $C$-rough isometry, if $d_{\calX}(x, gx)\leq r$ then $d_{\calY}(f(x), gf(x))\leq r+C.$ Let $S_{k, \calX}(A)=\#\{a\in A\mid d_{\calX}(z, az)\leq k\}$, where $z$ is the chosen basepoint of $\calX$, and define $S_{k,\calY}$ similarly.  We have $S_{r, \calX}(A)\leq S_{r+C, \calY}(A)$.  Thus 
    \begin{eqnarray*}
        \limsup_{r\to\infty}\frac{\log(S_{r, \calX}(A))}{r}&\leq& \limsup_{r\to\infty}\frac{\log(S_{r+C, \calY}(A))}{r}\\
        &=&\limsup_{r\to\infty}\frac{(r+C)\log(S_{r+C, \calY}(A))}{r(r+C)}\\
        &=&\limsup_{r\to\infty}\frac{\log(S_{r+C, Y}(A))}{r+C},
    \end{eqnarray*} which is the growth rate of $\calY$ in $A.$ A symmetric argument shows $\omega_{\calY}(A)=\omega_{\calX}(A)$.
\end{proof}

The following lemma is essentially immediate from Lemma \ref{lem:relative_growth_almost_isometries} and Lemma \ref{lem:rough sim decomp}, and completes the proof of Theorem \ref{thmi:transfer}.

\begin{lemma}\label{lem:relative growth, rough sim}
    Suppose that $G$ acts properly on $\calX$ and that $\calX$ and $\calY$ are roughly similar.  If $A, B \subset G$ so that $\omega_{\calX}(A) < \omega_{\calX}(B)$, then $\omega_{\calY}(A) < \omega_{\calY}(B)$.
\end{lemma}

\begin{proof}
    Lemma \ref{lem:rough sim decomp} says that every rough similarity is a composition of a scaling map and a rough isometry.  Since scaling maps clearly preserve growth gaps, we are done by Lemma \ref{lem:relative_growth_almost_isometries}.
\end{proof}

\subsection{Proof of Corollary \ref{cor:exponential convergence, intro}}
In this section, we prove a corollary which is an analog of \cite[Theorem B]{DDZ} for the $d_1$, $d_2$, and $d_\infty$ metrics on colorable HHSs. 
\begin{cor}\label{cor:consequencesDMGZ}
    Let $G$ be a non-elementary group containing a Morse element. Let $p\in \{1, 2, \infty\}$, and $(\calX, d_p)$ a $G$-LQC structure. Then Morse elements of $G$ are exponentially generic in $(\calX,d_p)$.
\end{cor}

\begin{proof}
    Morse elements are strongly contracting by Theorem \ref{thm:contracting, precise}. Consider the action of $G$ on the web graph $\hX$ of $\calX$. The space $\hX$ is geodesic, so \cite[Theorem A]{yang2020genericity} implies that Morse elements are exponentially generic in metric balls in $\hX$. The same is true for $\calX$ as there is a rough isometry between the two spaces.
\end{proof}

\subsection{Proof of Corollary \ref{cori:quasiconvex}}
We restate the corollary for the reader's convenience:

\begin{cor}
    Let $p\in\{1, 2, \infty\}$. Let $G$ be a group acting properly on a $G$-LQC structure $(\calX, d_p)$ with a Morse element, and assume $G$ is not virtually cyclic. If $H<G$ is an infinite-index quasi-convex subgroup, then $\omega_H(d_p) < \omega_G(d_p)$.
\end{cor}

\begin{proof}
    By \cite[Theorem 1.2]{legaspi2024growth}, for non-virtually cyclic groups $G$ acting properly with a strongly contracting element on a geodesic metric spaces with infinite index quasi-convex subgroups $H$, $\omega_H(d_p)<\omega_G(d_p)$. The LQC space $\calX$ is not geodesic, but the web graph $\hX$ of $\calX$ is. Thus the growth rate of $\hX$ in $H$ is strictly smaller than the growth rate of $\hX$ in $G$ as $G$ acts with a Morse element which is strongly contracting by Theorem \ref{thm:contracting, precise}. By \Cref{lem:relative_growth_almost_isometries}, the growth rate of $\calX$ in $H$ is also strictly smaller than the growth rate of $\calX$ in $G$.
\end{proof}

\subsection{Proof of Corollary \ref{cori:growth tightness}}
As noted in the introduction, Corollary \ref{cori:growth tightness} is modulo the gap in the literature as discussed in Remark \ref{rem:growth gap gap}.
\smallskip

We remind the reader of the relevant definition originally due to Arzhantseva--Lysenok \cite{arzhantseva2002growth}:

\begin{definition}\label{defn: growth tight}
    Let $G$ be a group acting on a metric space $(X, d)$.  The action of $G$ on $(X, d)$ is called \emph{\textbf{growth tight}} with respect to $d$ if, for every infinite normal subgroup $H<G$, $\omega_G(d)>\omega_{G/H}(d).$
\end{definition}

\begin{cor}
    Let $G$ be a finitely generated non-elementary group containing a Morse element and $(\calX, d_p)$ a $G$-LQC structure where $p\in\{1, 2, \infty\}.$ The action of $G$ on $(\calX, d_p)$ is growth-tight.
\end{cor}

\begin{proof}
    By Theorem \ref{thm:contracting, precise}, the Morse element of $G$ is strongly contracting.  Further, since $G$ contains a Morse element, $(\calX, d_p)$ is a quasiconvex space.  Consider the action of $G$ on $\hX$. The space $\hX$ is a geodesic space.  Thus by \cite[Theorem 6.4]{arzhantseva2015growth}, modulo the assumption that $\hX$ be proper, the action of $G$ on $\hX$ is growth tight.  By \Cref{lem:relative_growth_almost_isometries}, the same is true of the action on the space $(\calX, d_p).$
\end{proof}

\bibliographystyle{alpha}
\bibliography{main}

\end{document}